\documentclass[12pt,reqno]{amsart}

\usepackage[utf8]{inputenc} %input encoding for non-ASCII characters
\usepackage[T1]{fontenc} %T1 font encoding

\usepackage{amscd,graphicx,graphbox}
\usepackage[all]{xy}
\usepackage{fullpage}
\usepackage{subsupscripts}

\usepackage{ifthen}

\newboolean{workmode}
\setboolean{workmode}{false}

\newboolean{sections}
\setboolean{sections}{true}

\usepackage[indent=0.5cm]{parskip}

\usepackage{multicol}
	\AtBeginDocument{\addtocontents{toc}{\protect\setlength{\parskip}{0pt}}}
	\makeatletter
		\renewcommand*\l@subsection{\@tocline{2}{0pt}{2.75pc}{5pc}{}}
	\makeatother

	\usepackage[backend=bibtex,style=alphabetic,defernumbers=true,giveninits=false,doi=false,isbn=false,url=false,useprefix=true,maxnames=10,
	minnames=9,maxbibnames=99,maxalphanames=10,minalphanames=9,sorting = nyt,backref=false]{biblatex} %bibliography style
	\bibliography{bibliography.bib} %selects the correct bibliography file
	\DeclareFieldFormat{labelalpha}{\mkbibbold{#1}}
	\DeclareFieldFormat{extraalpha}{\mkbibbold{\mknumalph{#1}}}
	\AtBeginBibliography{
		\DeclareFieldFormat{labelalpha}{#1}
		\DeclareFieldFormat{extraalpha}{\mknumalph{#1}}
	}

\usepackage{amsmath}

	\DeclareFontFamily{U}{mathx}{}
	\DeclareFontShape{U}{mathx}{m}{n}{<-> mathx10}{}
	\DeclareSymbolFont{mathx}{U}{mathx}{m}{n}
	\DeclareMathAccent{\widehat}{0}{mathx}{"70}
	\DeclareMathAccent{\widecheck}{0}{mathx}{"71}

	\DeclareFontFamily{U}{mathx}{\hyphenchar\font45}
    \DeclareFontShape{U}{mathx}{m}{n}{<-> mathx10}{}
    \DeclareSymbolFont{mathx}{U}{mathx}{m}{n}
    \DeclareMathAccent{\widebar}{0}{mathx}{"73}    
	
\usepackage{amssymb}

\usepackage{amsthm}
\usepackage{thmtools} %fixes cref names
\usepackage{tikz-cd} %commutative diagrams
\usepackage{rotating} %for rotating symbols
\usepackage{stmaryrd} %for double square brackets
\usepackage{xcolor}
\definecolor{jaw}{rgb}{0,.5,0}  % for Jordan's comments
\definecolor{forestgreen}{rgb}{.2,.6,.2} % for citations
\definecolor{darkturquoise}{RGB}{33,108,115} %for links

\usepackage[colorlinks=true,linkcolor={darkturquoise},citecolor={forestgreen},urlcolor={darkturquoise}]{hyperref}
\usepackage[capitalise,nameinlink,noabbrev]{cleveref}
	\crefname{subsection}{Subsection}{subsections}
	\crefdefaultlabelformat{#2\textbf{#1}#3} %makes the numbers bold

\usepackage{fontawesome}
\newcommand{\ifwork}[1]{\ifthenelse{\boolean{workmode}}{#1}{}}
\newcommand{\comment}[1]{}
\newcommand{\mute}[1]{}
\newcommand{\printname}[1]{}

\ifwork{
	\renewcommand{\comment}[1]{{\marginpar{*}\ \scriptsize{#1}\ }}
	\renewcommand{\printname}[1]
	{{\color{brown}{\makebox[0pt]{\hspace{-1in}\raisebox{8pt}{\tiny #1}}}}}
}

\newcommand{\labell}[1]{\label{#1} \printname{#1}}

		\newcommand{\calA}{{\mathcal{A}}}

		\newcommand{\calD}{{\mathcal{D}}}
		
		\newcommand{\calF}{{\mathcal{F}}}

		\newcommand{\calP}{{\mathcal{P}}}

		\newcommand{\NN}{{\mathbb{N}}}  %natural numbers
		\newcommand{\RR}{{\mathbb{R}}}  %real numbers or cartesian space
		\newcommand{\ZZ}{{\mathbb{Z}}}  %integers

		\newcommand{\Diffeol}{\mathbf{Diffeol}} %diffeological spaces
		\newcommand{\id}{{\operatorname{id}}}  %identity
        \newcommand{\Plots}{{\mathbf{Plots}}} %plot category
		\newcommand{\pr}{{\operatorname{pr}}} %projection
        \newcommand{\Sik}{{\mathbf{Sik}}} %Sikorski spaces
        \newcommand{\str}{{\operatorname{str}}} %stratified
		\newcommand{\tr}{{\operatorname{tr}}} %trace
		\newcommand{\Vect}{{\mathbf{Vect}}} %Vector Spaces
		
		\renewcommand{\O}{{\operatorname{O}}} %orthogonal
		\newcommand{\SO}{{\operatorname{SO}}}  %special orthogonal
		\newcommand{\CIN}{{C^\infty}}   %infinitely differentiable
		\newcommand{\del}{\partial}  % del
		\newcommand{\eps}{\varepsilon}  %var epsilon
        \newcommand{\ra}{\rightarrow}

		\usepackage{faktor}

		\makeatletter
		\DeclareRobustCommand*{\mfaktor}[3][]
		{
		   { \mathpalette{\mfaktor@impl@}{{#1}{#2}{#3}} }
		}
		\newcommand*{\mfaktor@impl@}[2]{\mfaktor@impl#1#2}
		\newcommand*{\mfaktor@impl}[4]{
		   \settoheight{\faktor@zaehlerhoehe}{\ensuremath{#1#2{#3}}}%
		   \settoheight{\faktor@nennerhoehe}{\ensuremath{#1#2{#4}}}%
		      \raisebox{-0.5\faktor@zaehlerhoehe}{\ensuremath{#1#2{#3}}}%
		      \mkern-4mu\diagdown\mkern-5mu%
		      \raisebox{0.5\faktor@nennerhoehe}{\ensuremath{#1#2{#4}}}%
		}
		\makeatother

	\newcommand{\ifsection}[2]{\ifthenelse{\boolean{sections}}{#1}{#2}} % Sets numbering for environments based on sections boolean value (at top of this document).

		\theoremstyle{plain}
		\ifsection{
			\newtheorem{theorem}{Theorem}[section] % follows section numbers
		}
		{
			\newtheorem{theorem}{Theorem} % does not follow section numbers
		}
		\newtheorem*{theorem*}{Theorem}
		\newtheorem{proposition}[theorem]{Proposition}
		\newtheorem{corollary}[theorem]{Corollary}
		\newtheorem*{conjecture*}{Conjecture}
		
		\newtheorem{lemma}[theorem]{Lemma}
		\newtheorem*{lemma*}{Lemma}

		\theoremstyle{definition}
		\newtheorem{definitionx}[theorem]{Definition}
		\newtheorem{examplex}[theorem]{Example}

		\newtheorem{notationx}[theorem]{Notation}
		\newtheorem{remarkx}[theorem]{Remark}

		\crefname{definitionx}{Definition}{Definitions}
		\crefname{examplex}{Example}{Examples}
		\crefname{examplesx}{Examples}{Examples}
		\crefname{notationx}{Notation}{Notations}
		\crefname{remarkx}{Remark}{Remarks}



	\newenvironment{definition}
		{\pushQED{\qed}\definitionx}
		{\popQED\enddefinitionx}

	\newenvironment{example}
		{\pushQED{\qed}\examplex}
		{\popQED\endexamplex}

	\newenvironment{notation}
		{\pushQED{\qed}\notationx}
		{\popQED\endnotationx}
  
	\newenvironment{remark}
		{\pushQED{\qed}\remarkx}
		{\popQED\endremarkx}

	\subjclass[2020]{Primary 57S05; Secondary 53C99}

	\keywords{compact Lie group action, orbit space, diffeological tangent bundle, stratified tangent bundle} 

\begin{document}

	\author{Isaac Cinzori}
	\address{Department of Mathematics, Michigan State University, Wells Hall, East Lansing, MI 48824, USA}
	\email{cinzorii@msu.edu}
    
    \author{Jordan Watts}
	\address{Department of Mathematics, Central Michigan University, Pearce Hall 214, Mount Pleasant, MI 48859, USA}
	\email{jordan.watts@cmich.edu}
  
	\title{Tangent Bundles of Orbit Spaces}
	\date{\today}

	\begin{abstract}
        Given a proper Lie group action, we show that the diffeological internal tangent space at each point of the orbit space is isomorphic to the stratified tangent space at that point.  In terms of the traditional Sikorski structure on the stratified tangent bundle, this and the diffeological internal tangent bundle structure form a compatible triple.  However, in general, this is not a reflexive triple, and the induced topologies do not coincide.
	\end{abstract}

	\maketitle

	\thispagestyle{empty}

    \tableofcontents

%%%%%%%%%%%%%%%%%%%%%%%%%%%%%%%%%%%%%%%%%%%%%%%%
\section{Introduction}\labell{s:intro}
%%%%%%%%%%%%%%%%%%%%%%%%%%%%%%%%%%%%%%%%%%%%%%%%

In the theory of stratified spaces, there is a standard tangent bundle that is constructed as the union of the tangent bundles of each of the strata \cite{pflaum}.  This allows one to perform calculus on these spaces, and to give proper context to concepts such as the famous Whitney conditions.  In order to construct this ``stratified tangent bundle'', one requires a global smooth structure on the stratified space, and this can be accomplished via a Sikorski structure \cite{sikorski,sniatycki} (or, equivalently, a ``reduced differentiable structure'' \cite{NGSds,mestre} or ``reduced $\CIN$-scheme structure'' \cite{mestre,lerman:cartan}).  In brief, such a structure is a ring of real-valued functions on the space that one declares to be smooth; this ring, in turn, is chosen so that the space locally embeds into Euclidean spaces such that the manifold structures on each stratum are induced.  Such a Sikorski structure is called ``subcartesian'' and the stratification ``smooth'' \cite{sniatycki}.

An opposite approach to singular spaces, including stratified spaces, is diffeology.  A diffeological structure determines which parametrizations of the space are smooth.  Within this theory is the so-called ``internal tangent bundle'', which uses the parametrizations to construct linear spaces at each point, which in turn are bundled together with a natural diffeology \cite{CW}.  (See \cite{taho,blohmann:elastic} for other definitions of tangent structures for diffeological spaces.)  One may ask how these two different notions of tangent bundle interact.

In this paper, we consider this question in the case of an orbit space of a proper Lie group action.  Here, the orbit space is naturally equipped with a quotient diffeology and quotient Sikorski space.  It follows from the Slice Theorem and a theorem of Schwarz \cite{schwarz} that the quotient Sikorski structure is subcartesian (\cref{c:schwarz}).  Moreover, the orbit-type stratification on the orbit space is smooth with respect to this structure (\cref{t:ots-strat}).  The diffeology and Sikorski structure are also compatible in the sense that the composition of every function of the Sikorski structure with a parametrization of the diffeology is smooth in the classical sense (\cref{c:schwarz2}).  So, how do the internal tangent bundle and stratified tangent bundle interact in this setting?

The first author proves in his thesis \cite{cinzori} that the internal tangent space at a point of the orbit space is isomorphic to the stratified tangent space at that point (\cref{t:cinzori}).  Therefore, there is a natural bijection between the internal tangent bundle and the stratified tangent bundle that respects the tangent bundle projections (\cref{p:bijection}); this means we can identify the two sets underlying the tangent bundles.  With this in mind, we show that the diffeology and Sikorski structure on these tangent bundles (identified as the same set) are compatible in the sense above (\cref{p:tbdle-orbitsp}).  Furthermore, each of the diffeology and the Sikorski structures are completely determined by the other if and only if there are no singular strata (\cref{t:reflexive}).

We use the language of triples to compare diffeologies and Sikorski structures on the same underlying set (\cref{ss:comp-triples}); this allows for easier study of  invariants of a space that normally are only captured by parametrizations (such as connectivity) or separately by functions (such as topological separability) \cite{watts:phd,BKW,virgin,KW:convex}.

In this paper we consider the orbit-type stratification as defined in \cite{wall} equipped with the classical Sikorski smooth structure, as in \cite{pflaum,sniatycki}.  For the so-called Klein stratification on the orbit space of a Lie group action induced by diffeological local diffeomorphisms, see \cite{gurer-iglesias}.

This paper is broken down as follows.  In \cref{s:prelim}, we review the basic diffeological material needed.  In \cref{s:intTsp}, we review internal tangent spaces and present the main results proven by the first author in \cite{cinzori}; namely, that for a linear representation of a compact Lie group, the tangent space at $[0]$ of the orbit space can be identified with the subspace of fixed points (\cref{p:cinzori}).  Using the Slice Theorem this gives a description of the internal tangent space at any point of the orbit space of a proper Lie group action (\cref{t:cinzori}).  In \cref{s:intTbdles}, we review the internal tangent bundle, Sikorski spaces, smooth stratified spaces, the orbit-type stratification, and compatible/reflexive triples.  We prove the bijection between the internal and stratified tangent bundles mentioned above (\cref{p:bijection}) and recast this using compatible triples (\cref{p:tbdle-orbitsp}).  We consider when these triples are ``reflexive'' (\cref{t:reflexive}), that is, we determine when they induce one another.  We end the paper with an example showing that the natural topologies induced by the diffeology and Sikorski structures on the tangent bundle do not generally agree.

%%%%%%%%%%%%%%%%%%%%%%%%%%%%%%%%%%%%%%%%%%%%%%%%
\section{Preliminaries}\labell{s:prelim}
%%%%%%%%%%%%%%%%%%%%%%%%%%%%%%%%%%%%%%%%%%%%%%%%    

We review the diffeological theory required for this paper.  For more details and proofs of claims, see \cite{iglesias}.

\begin{definition}[Diffeology]\labell{d:diffeol}
    Given a set $X$, a \textbf{parametrization of $X$} is any (set theoretical) map $p\colon U_p \ra X$ where $U_p$ is a \textbf{Euclidean open set}; that is, an open subset of $\RR^n$ for some non-negative integer $n$. A \textbf{diffeology on $X$} is a family of parametrizations of $X$, denoted $\calD_X$, which satisfies three conditions:
        \begin{enumerate}
            \item \textbf{Covering:} Every constant parametrization of $X$ lies in $\calD_X$.
            
            \item \textbf{Smooth compatibility:} For every parametrization $p$ in $\calD_X$ and every smooth map $f\colon V\to U_p$ of Euclidean open sets, the composition $p\circ f$ is in $\calD_X$. 
            \item \textbf{Locality:} If $p$ is a parametrization of $X$ such that for every $u\in U_p$ there is an open neighborhood $V\subseteq U_p$ of $u$ for which the restriction $p|_V$ lies in $\calD_X$, then $p\in \calD_X$.
        \end{enumerate}

    A set $X$ equipped with a diffeology $\calD_X$ is called a \textbf{diffeological space}, and the parametrizations in $\calD_X$ are called \textbf{plots}.  

    A function $F\colon X\ra Y$ between diffeological spaces is \textbf{diffeologically smooth} if $F\circ p\in\calD_Y$ for all $p\in\calD_X$. If $F$ is invertible with diffeologically smooth inverse, then $F$ is called a \textbf{diffeological diffeomorphism}.  

    The collection of all diffeological spaces with diffeologically smooth maps between them forms a category denoted $\Diffeol$.
\end{definition}

  The category $\Diffeol$ is closed under taking subsets, quotients, products, coproducts, and function spaces.  (In fact, $\Diffeol$ is a complete and cocomplete quasi-topos \cite{BH}.)  

\begin{example}[Smooth manifolds]\labell{x:mfld1}
    Let $M$ be a smooth manifold.  The \textbf{standard diffeology of $M$} is the collection of all smooth maps from Euclidean open sets into $M$.  Smooth maps between manifolds are exactly the diffeologically smooth maps, and smooth manifolds with smooth maps between them form a full subcategory of $\Diffeol$.
\end{example}

\begin{definition}[Subset diffeology]\labell{x:subset-diffeol}
    Given a diffeological space $X$ and a subset $Y$, the \textbf{subset diffeology} on $Y$ is the collection of all plots of $X$ with image in $Y$.
\end{definition}

\begin{example}[Semi-algebraic variety]\labell{x:semi-alg-var}
    Let $S\subseteq\RR^n$ be a \textbf{semi-algebraic variety}; that is, a subset given by the relations 
    $$S=\{x\in\RR^n\mid r_i(x)>0 \text{ for } i=1,\dots k; \text{ and } s_j(x)=0 \text{ for } j=1,\dots,\ell\}$$ for fixed polynomials $r_i$ and $s_j$.  The subset diffeology on $S$ is all smooth maps $p$ from Euclidean open sets into $\RR^n$ satisfying $r_i\circ p>0$ and $s_j\circ p=0$.
\end{example}

Inclusion maps are special cases of inductions:

\begin{definition}[Induction]\labell{d:induction}
    Given a diffeologically smooth injection $F\colon X\to Y$, if for every $p\in\calD_Y$ with image in $F(X)$ there is a plot $q\in\calD_X$ such that $p=F\circ q$, then $F$ is an \textbf{induction}.
\end{definition}

Moving onto quotient spaces:

\begin{definition}[Quotient diffeology]\labell{d:quot-diffeol}
    Given a diffeological space $X$ and an equivalence relation $\sim$ on $X$ with quotient map $\pi\colon X\to X/\!\sim$, the \textbf{quotient diffeology} on $X/\!\sim$ consists of all parametrizations $p$ that locally lift to plots of $X$; that is, $p\colon U_p\to X/\!\sim$ is a plot if for every $u\in U_p$ there is an open neighborhood $V$ of $u$ and a plot $q\colon V\to X$ such that $\pi\circ q=p|_V$.  We will denote the class of $x\in X$ by $[x]$.
\end{definition}

\begin{example}[Orbit space of Lie group action]\labell{x:orbit-sp}
    Let $G$ be a Lie group $G$ acting on a manifold $M$.  The orbit space $M/G$ comes equipped with the quotient diffeology.
\end{example}

Quotient maps are examples of a more general concept:

\begin{definition}[Subduction]\labell{d:subduction}
    Given a diffeologically smooth surjection $F\colon X\to Y$, if for every plot $p$ of $Y$, there is a \textbf{local lift} $q$ of $p$ against $F$; that is, for every $u\in U_p$, there is an open neighborhood $V$ of $u$ and a plot $q\colon V\to X$ such that $F\circ q=p|_V$, then $F$ is a \textbf{subduction}.
\end{definition}

Sets of maps also come with natural diffeological structures.

\begin{definition}[Functional diffeology]\labell{d:functional-diffeol}
    Given diffeological spaces $X$ and $Y$, denote by $\calD(X,Y)$ the set of diffeologically smooth maps between them.  A parametrization $p$ of $\calD(X,Y)$ is a plot of the \textbf{functional diffeology} if $$p^\sharp\colon U\times X\to Y\colon (u,x)\mapsto p(u)(x)$$ is diffeologically smooth.
\end{definition}

Every diffeological space has an underlying topology.

\begin{definition}[D-topology]\labell{d:dtop}
    Given a diffeological space $X$, the strongest topology on $X$ for which the plots are continuous is the \textbf{D-topology}.  A subset $A\subseteq X$ is open if and only if $p^{-1}(A)$ is open in $U_p$ for every $p\in\calD_X$.
\end{definition}

\begin{example}[Quotient topology]\labell{x:quot-top}
    Let $X$ be a diffeological space with an equivalence relation $\sim$. The quotient topology on $X/\!\sim$ is equal to the D-topology induced by the quotient diffeology.
\end{example}

\begin{example}[Manifold topology]\labell{x:dtop}
    It is straightforward to show that the standard topology on a manifold is equal to the D-topology induced by the standard diffeological structure.  Since a manifold is a gluing of its chart codomains, it is in fact enough to show this for Euclidean spaces and apply \cref{x:quot-top}.
\end{example}

Diffeologies are often generated by only a few plots.

\begin{definition}[Covering family]\labell{d:covering}
    Given a diffeological space $X$, a subset $\calF\subseteq\calD_X$ is a \textbf{covering family of $X$} (or \textbf{generates} $\calD_X$) if for every plot $p\in\calD_X$ and every $u\in U_p$, there is an open neighborhood $V$ of $u$, a plot $q\in\calF$, and a smooth $f\colon V\to U_q$ such that $$p|_V = q\circ f.\eqno\qedhere$$
\end{definition}

\begin{example}[Covering family of a manifold]\labell{x:covering}
    Given a manifold $M$ with an atlas $\calA=(\varphi_\alpha)_{\alpha\in A}$, the inverse charts $\varphi_\alpha^{-1}$ are plots of $M$ that generate the standard diffeology.
\end{example}

%%%%%%%%%%%%%%%%%%%%%%%%%%%%%%%%%%%%%%%%%%%%%%%%%%%%%%%%%%%%%%%%%%%%%%
\section{Internal Tangent Spaces}\labell{s:intTsp}
%%%%%%%%%%%%%%%%%%%%%%%%%%%%%%%%%%%%%%%%%%%%%%%%%%%%%%%%%%%%%%%%%%%%%%

In this section, we review the notion of internal tangent space (see \cite{CW} for details), compute this at $0$ of the orbit space of a linear action of a compact Lie group (\cref{p:cinzori}), and via the Slice Theorem obtain the main result of the first author's thesis \cite{cinzori} in \cref{t:cinzori}. 

%% %% %% %%
\subsection{Definition and Initial Computations}\labell{ss:intTsp-init}
%% %% %% %%

The idea of an internal tangent space at a point $x$ of a diffeological space $X$, introduced in \cite{hector} and studied extensively in \cite{CW}, is intuitively simple: it is the direct sum in the category $\Vect_\RR$ of real vector spaces of all tangent spaces $T_uU_p$ in which $p(u)=x$ with $p\in\calD_X$, modulo the equivalence relation generated by the commutative triangles

$$\xymatrix{
    u \ar@{}[r]|{\in} \ar@{|->}[ddrr] \ar@/^2pc/@{|->}[rrrr] & U_p \ar[dr]_{p} \ar[rr]^{f} && U_{p'} \ar[dl]^{p'} & u' \ar@{}[l]|{\ni} \ar@{|->}[ddll] \\
     && X && \\
     && x. \ar@{}[u]|{\rotatebox{90}{\scalebox{0.75}{$\in$}}} && \\
}$$
Here, a vector $v\in T_uU_p$ is equivalent to $v'\in T_{u'}U_{p'}$ if $f_*v=v'$.  Unfortunately, the notation quickly becomes very cumbersome.  In \cite{CW}, the authors are able to make the notation friendlier and define the internal tangent space as a colimit, at the expense of passing to germs of pointed plots, which we now define.

\begin{definition}[Germs of pointed plots]\labell{d:pointed}
    Given a diffeological space $X$ and $x\in X$, a plot $p$ is \textbf{pointed at $x$} if $0\in U_p$ with $p(0)=x$.  Given a pointed plot $p$ at $x$, the \textbf{germ of $p$ at $x$} is the equivalence class of $p$ under the equivalence relation: $p\sim q$ if there are open neighborhoods $V$ and $W$ of $0$ in $U_p$ and $U_q$, resp., such that $p|_V=q|_W$; in particular, $V=W$.

    Denote the germ of $p$ by $p$ itself.  The set of germs of pointed plots at $x\in X$ form the collection of objects of a category $\Plots(X;x)$ whose arrows $p\to q$ are germs at $0$ of smooth functions $f\colon U_p\to U_q$ sending $0$ to $0$ such that $q\circ f=p$; denote the germ of $f$ at $0$ by $f$ itself:
    
    $$\begin{gathered}[b]\xymatrix{
        0 \ar@{}[r]|{\in} \ar@{|->}[ddrr] \ar@/^2pc/@{|->}[rrrr] & U_p \ar[dr]_{p} \ar[rr]^{f} && U_{q} \ar[dl]^{q} & 0 \ar@{}[l]|{\ni} \ar@{|->}[ddll] \\
         && X && \\
         && x. \ar@{}[u]|{\rotatebox{90}{\scalebox{0.75}{$\in$}}} && \\
    }\\[-\dp\strutbox]\end{gathered}\eqno\qedhere$$
\end{definition}

The internal tangent space at a point $x\in X$ of a diffeological space $X$ is a colimit of a functor defined over $\Plots(X;x)$; we also give a concrete definition, which is useful for computations.

\begin{definition}[Internal tangent space]\labell{d:intTsp}
    Given a diffeological space $X$ and a point $x\in X$, the \textbf{internal tangent space of $X$ at $x$}, denoted $T_xX$, is the colimit of the functor $T_0\colon\Plots(X;x)\to\Vect_\RR$, sending a germ of a plot $p$ at $x$ to $T_0U_p$ and an arrow $f\colon p\to q$ to the linear map $f_*|_0$; this is well-defined as tangent vectors can be defined on Euclidean open sets via germs.

    More concretely, define
    $$L_{X,x}:=\bigoplus_{p\in\Plots(X;x)_0}T_0U_p,$$ where $\Plots(X;x)_0$ stands for the objects (the plots) of the category, and
    $$T_xX:=L_{X,x}/R_{X,x}$$ where $R_{X,x}$ is the linear subspace generated by differences $v-f_*v$ for all $v\in T_0U_p$ and arrows $f$ of $\Plots(X;x)$ with source $p$.

    In the definition of $T_xX$, denote by $P_x$ the linear quotient map $L_{X,x}\mapsto T_xX$, the inclusion of $T_0U_{p}$ into $L_{X,x}$ by $\iota_{p,x}$, and the composition $$p_*:=P_x\circ\iota_{p,x}.$$
    We will identify each $T_0U_{p}$ as a direct summand of $L_{X,x}$ (and so, in particular, the $0$-vector of $L_{X,x}$ is contained in each $T_0U_{p}$). 

    If $F\colon X\to Y$ is a diffeologically smooth map, then for $x\in X$ and $p_*v\in T_xX$ represented by $v\in T_0U_p$, define $$F_*|_x\colon T_xX\to T_{F(x)}Y\colon p_*v\mapsto (F\circ p)_*v.$$ This is well-defined since the summands $T_0U_p$ of $L_{X,x}$ in the definition of $T_xX$ also appear as summands in the corresponding direct sum for $T_{F(x)}Y$, and the subspace $R_{X,x}$ appears as a subspace of $R_{Y,F(x)}$.
\end{definition}

We collect some properties of internal tangent spaces from \cites{CW,cinzori}.

\begin{proposition}[Properties of the internal tangent space]\labell{p:intTsp}
    Let $X$ be a diffeological space and fix $x\in X$.
    \begin{enumerate}
        \item\labell{i:local}If $U\subseteq X$ is an open neighborhood of $x$, then $T_xU=T_xX$.

        \item\labell{i:invt}If $Y$ is a diffeological space and $F\colon X\to Y$ a diffeomorphism, then $$F_*|_x\colon T_xX\to T_{F(x)}Y$$ is a linear isomorphism.

        \item\labell{i:covering}Suppose $\calF$ is a covering family of $\calD_X$. Denote  $$L_{\calF,x}:=\bigoplus_{p\in\calF\cap\Plots(X;x)}T_0U_p\subseteq L_{X,x}.$$ Then $$L_{\calF,x}/(L_{\calF,x}\cap R_{X,x})\cong T_xX.$$
    \end{enumerate}
\end{proposition}

\begin{proof}
    \cref{i:local} is \cite[Proposition 3.6]{CW}.  A diffeomorphism $F\colon X\to Y$ induces an isomorphism of categories $\Plots(X;x)\to\Plots(Y;F(x))$, from which \cref{i:invt} follows. Finally, \cref{i:covering} follows from the fact that $L_{X,x}=L_{\calF,x}+R_{X,x}$ and the Second Isomorphism Theorem.
\end{proof}

When one attempts to prove that the internal tangent space is equal to something specific, choosing the right covering family and utilizing \cref{i:covering} of \cref{p:intTsp} often simplifies proofs.  In fact, if the covering family consists of one plot, then under certain circumstances we can simplify matters significantly, which is the content of the lemma below.  First, some notation.

\begin{notation}\labell{n:R}
    Given a diffeological space $X$ with covering family $\calF$ and $x\in X$, denote by $R_{\calF,x}$ the linear subspace of $L_{\calF,x}$ generated by differences $v-f_*v$ where $f\colon p\to q$ is any arrow in $\Plots(X;x)$ with $p,q\in\calF$ and $v\in T_0U_p$.
\end{notation}

Given a covering family $\calF$ of a diffeological space $X$, it is not \emph{a priori} clear when an element of $L_{\calF,x}\cap R_{X,x}$ is in $R_{\calF,x}$: the operations of taking a span and intersecting do not always commute. The following lemma, based on \cite[Example II.12]{cinzori}, gives a criterion for when $L_{\calF,x}\cap R_{X,x}=R_{\calF,x}$.  This is crucial in \cref{x:euclidean,p:cinzori}.

\begin{lemma}\labell{l:generator}
    Given a diffeological space $X$, a point $x\in X$, and a covering family of $\calD_X$ consisting of a single plot $\calF=\{p\}$, if for every pair of arrows $f_1,f_2\colon q\to p$ in $\Plots(X;x)$ and every $w\in T_0U_q$ we have
    $$(f_2)_*w-(f_1)_*w\in R_{\calF,x},$$ then
    $$T_xX\cong T_0U_p/R_{\calF,x}.$$
\end{lemma}

\begin{proof}
    Suppose for every pair of arrows $f_1,f_2\colon q\to p$ in $\Plots(X;x)$, $$(f_2)_*w-(f_1)_*w\in R_{\calF,x}$$ for all $w\in T_0U_q$.
    By hypothesis, $L_{\calF,x}=T_0U_p$.  By \cref{i:covering} of \cref{p:intTsp}, it suffices to show $$T_0U_p\cap R_{X,x}=R_{\calF,x}.$$  Since $R_{\calF,x}\subseteq T_0U_p\cap R_{X,x}$ by definition, we must show the opposite containment.  Given $v\in T_0U_p\cap R_{X,x}$, there exist $k\in\NN$, arrows $f_i\colon p_i\to q_i$ in $\Plots(X;x)$, and vectors $v_i\in T_0U_{p_i}$ such that 
    \begin{equation}\labell{e:covering}
        v=\sum_{i}^kv_i-(f_i)_*v_i.
    \end{equation}
    
    Since $p$ generates $\calD_X$, for each $i$ there exists an arrow $g_i\colon q_i\to p$ in $\Plots(X;x)$, and so for each $i$ $$v_i-(f_i)_*v_i=\Big(v_i-(g_i\circ f_i)_*v_i\Big)-\Big((f_i)_*v_i-(g_i)_*(f_i)_*v_i\Big).$$  On the right-hand side of the above equation the second term in each parenthesized grouping is contained in $T_0U_p$.  Therefore, without loss of generality, we may assume that $q_i=p$ for each $i$ in \cref{e:covering}.

    We proceed by induction on $k$.  If $k=1$, then both $v_1$ and $(f_1)_*v_1$ are in $T_0U_p$, and so $v=v_1-(f_1)_*v_1$ is in $R_{\calF,x}$.
    
    Suppose it is true for some $\ell\geq 1$ that when $v\in T_0U_p\cap R_{X,x}$ can be expressed as the sum of $k\leq\ell$ differences $v_i-(f_i)_*v_i$ with $f_i\colon p_i\to p$ arrows in $\Plots(X;x)$ as in \cref{e:covering}, then $v\in R_{\calF,x}$. Consider the case where $k=\ell+1$. Let $v$ be as in \cref{e:covering}.  If any $v_i\in T_0U_p$, then by the induction hypothesis, we can conclude that $v\in R_{\calF,x}$.  Suppose otherwise: that $v_i\notin T_0U_p$ for all $i$.  Since $v\in T_0U_p$, then by \cref{e:covering}, $\sum_{i=1}^k v_i=0$.  There is some positive integer $m\leq k$ such that, after re-indexing, $$p_1=\cdots=p_m$$ for a maximal collection of equivalent germs of plots in the collection $\{p_i\}_{i=1}^k$.  If $m=1$, then we must have $v_1=0$, and hence $(f_1)_*v_1=0$, and again we are done by the induction hypothesis.  Suppose $m>1$.  Since $v\in T_0U_p$, we have $$\sum_{i=1}^mv_i=0.$$  Thus,
    $$\sum_{i=1}^mv_i-(f_i)_*v_i=0+\sum_{i=1}^{m-1}\Big((f_m)_*v_i-(f_i)_*v_i\Big)\in R_{\calF,x}$$ where the last inclusion is by hypothesis.  The result now follows from the induction hypothesis.    
\end{proof}
  
\begin{example}[Euclidean space]\labell{x:euclidean}
    Consider the internal tangent space at $0\in\RR^n$; denote this by $T$ for the purposes of this example.  The covering family $\calF=\{\id_{\RR^n}\colon\RR^n\to\RR^n\}$ generates the standard diffeology of $\RR^n$.  By \cref{i:covering} of \cref{p:intTsp}, $$T\cong L_{\calF,0}/(L_{\calF,0}\cap R_{\RR^n,0}).$$
    Consider two arrows $f_1,f_2\colon q\to\id_{\RR^n}$ in $\Plots(\RR^n;0)$ and let $v\in T_0U_q$.  Since $$q=\id_{\RR^n}\circ f_1=\id_{\RR^n}\circ f_2,$$ we have $f_1=f_2=q$, and so $$(f_1)_*v-(f_2)_*v=0\in R_{\calF,0}.$$  By \cref{l:generator}, $$T\cong L_{\calF,0}/R_{\calF,0}.$$

    Given $w\in T$ and $g\colon\id_{\RR^n}\to\id_{\RR^n}$ an arrow in $\Plots(\id_{\RR^n},0)$, $$w-g_*w\in R_{\calF,0}.$$  But since $\id_{\RR^n}\circ g=\id_{\RR^n}$, in fact $g=\id_{\RR^n}$, and $w-g_*w=0$.  Thus $R_{\calF,0}=0$, and $T=L_{\calF,0}=T_0\RR^n$.  Since translations in $\RR^n$ are diffeomorphisms, that the internal tangent space at $x\in\RR^n$ is $T_x\RR^n$ follows from \cref{i:invt} of \cref{p:intTsp}.
\end{example}

\begin{example}[Manifold]\labell{x:mfld}
    Let $M$ be a smooth manifold.  It follows from \cref{i:local,i:invt} of \cref{p:intTsp} and \cref{x:euclidean} that for any $x\in M$, the internal tangent space at $x$ is the standard $T_xM$.
\end{example}

%% %% %% %%
\subsection{Orthogonal Group Actions}\labell{ss:ortho}
%% %% %% %%

We now consider the internal tangent space at $[0]$ of $\RR^n/G$, where $G$ is a compact Lie group acting on $\RR^n$ linearly; without loss of generality, we may assume that $G\subseteq\O(n)$ and that the action is effective.

\begin{notation}\labell{n:fixed-pts}
    Given a Lie group $G$ acting on a manifold $M$, denote by $M^G$ the points of $M$ fixed by $G$.  If $M$ is a vector space and the action linear, then $M^G$ is a linear subspace.
\end{notation}

The purpose of this subsection is to prove the following:

\begin{proposition}\labell{p:cinzori}
    Given a closed subgroup $G$ of $\O(n)$ acting on $\RR^n$, $$T_{[0]}(\RR^n/G)\cong (T_0\RR^n)^G.$$
\end{proposition}

We begin with two examples \cite[Examples II.19, IV.6]{cinzori}.

\begin{example}[$\ZZ_2\circlearrowright\RR$]\labell{x:z2-on-R}
    Consider the action of $\ZZ_2$ on $\RR$ by reflection: $$\pm1\cdot x=\pm x.$$  The orbit space $\RR/\ZZ_2$ has a singularity at $[0]$.  While the underlying set can be identified with the closed ray $[0,\infty)$, the quotient diffeology on $\RR/\ZZ_2$ is not equal to the subset diffeology on $[0,\infty)\subset\RR$, which is a manifold-with-boundary; see \cite[Exercise 51]{iglesias} with solution at the back of the book.  

    The quotient diffeology on $\RR/\ZZ_2$ is generated by the quotient map $$\calF=\{\pi\colon\RR\to\RR/\ZZ_2\}.$$  Fix $v\in T_0\RR=L_{\calF,[0]}$ and let $g\colon\RR\to\RR$ be the map $g(x)=-x$, which is an arrow $\pi\to\pi$ in $\Plots(\RR/\ZZ_2;[0])$.  Then $$v-g_*v=2v\in T_0\RR\cap R_{\RR/\ZZ_2,[0]}.$$ Then $v\in T_0\RR\cap R_{\RR/\ZZ_2,[0]}$, and we conclude by \cref{i:covering} of \cref{p:intTsp} that $T_{[0]}(\RR/\ZZ_2)$ is trivial.
\end{example}

The above example also appears as \cite[Example 3.24]{CW}, where the fact that it is sufficient to only use smooth curves to define the internal tangent vectors is used, as opposed to a generating plot.

\begin{example}[$\SO(3)\circlearrowright\RR^3$]\labell{x:SO3-on-R3}
    Consider the action of $\SO(3)$ on $\RR^3$ by rotations about the origin.  The orbit space $\RR^3/\SO(3)$, while homeomorphic to the orbit space of \cref{x:z2-on-R}, it is not diffeologically diffeomorphic; see \cite[Exercise 50]{iglesias} with solution at the back of the book.

    The quotient diffeology on $\RR^3/\SO(3)$ is again generated by the quotient map $$\calF=\{\pi\colon\RR^3\to\RR^3/\SO(3)\}.$$  Fix $v\in T_0\RR^3=L_{\calF,[0]}$, and consider the three elements $g_1,g_2,g_3\in\SO(3)$ (which induce arrows $\pi\to\pi$ in $\Plots(\RR^3/\SO(3);[0])$) defined as
        $$g_1:=\left[\begin{array}{ccc}
        -1 & 0 & 0 \\
        0 & 1 & 0 \\
        0 & 0 & -1 \\
        \end{array}\right], \quad
        g_2:=\left[\begin{array}{ccc}
        -1 & 0 & 0 \\
        0 & -1 & 0 \\
        0 & 0 & 1 \\
        \end{array}\right], \quad \text{and} \quad
        g_3:=\left[\begin{array}{ccc}
        1 & 0 & 0 \\
        0 & -1 & 0 \\
        0 & 0 & -1 \\
        \end{array}\right].$$
    Note that $g_3=g_2g_1$, and
    $$4v=\big(v-(g_1)_*v\big)+\big(v-(g_2)_*v\big)+\big(v-(g_3)_*v\big)\in R_{\RR^3/\SO(3),[0]}.$$ By \cref{i:covering} of \cref{p:intTsp}, $T_{[0]}(\RR^3/\SO(3))$ is trivial.
\end{example}

Since the quotient diffeology on $\RR^n/G$ is generated by the quotient map $\pi\colon\RR^n\to\RR^n/G$, we will employ \cref{l:generator} with $\calF=\{\pi\}$.  The goal is to prove that $R_{\{\pi\},[0]}=\left((T_0\RR^n)^G\right)^\perp$, which will require two lemmas.  The proof of the first is inspired by \cref{x:SO3-on-R3}.

\begin{lemma}\labell{l:perp1}
    $\left((T_0\RR^n)^G\right)^\perp\subseteq R_{\{\pi\},[0]}$.
\end{lemma}

\begin{proof}
    For ease of notation, set $F:=(T_0\RR^n)^G$.  Fix $v\in F^\perp$.  We claim there exists a positive integer $m$, and for each $i=1,\dots,m$, constants $c_i\in\RR$ and group elements $g_i\in G$ such that 
    \begin{equation}\labell{e:perp1a}
         v = \sum_{i=1}^m\left(c_iv - c_i(g_i)_*v\right) \quad \text{and} \quad 1 = \sum_{i=1}^m c_i.
    \end{equation}
    Such a solution to this linear system would prove the lemma, as $g_i\colon\pi\to\pi$ is an arrow in $\Plots(\RR^n/G;[0])$ for each $i$. 

    Suppose $G$ is finite.  Since averaging over $G$ is linear and equal to the orthogonal projection from $\RR^n$ onto $(\RR^n)^G$ \cite[Proposition 4.2.1]{DK}, and since $T_0\RR^n$ and $\RR^n$ are $G$-equivariantly linearly isometric, averaging over $G$ in $T_0\RR^n$ is equal to the orthogonal projection onto $F$.  Set each $c_i=\frac{1}{|G|}$ for each $i=1,\dots,m:=|G|$ and let the $g_i$ run over all elements of $G$. The left side of \cref{e:perp1a} is $$v=v-\frac{1}{|G|}\int_G g_*v\;dg,$$ which is true, and so we have found a solution for this case.

    Suppose $G$ is infinite.  Let $\{(g_i)_*v\}_{i=1}^{m-1}$ be a maximal linearly independent set in $F^\perp$.  Consider the linear system
    \begin{equation}\labell{e:perp1c}
        \sum_{i=1}^{m}c_i(g_i)_*v=0 \quad \text{and} \quad \sum_{i=1}^mc_i=1
    \end{equation}
    where $g_{m}\in G$ is to be determined later.  This linear system has $(n+1)\times(m+1)$ augmented matrix
    $$\left[\begin{array}{cccc|c}
        (g_1)_*v & \cdots & (g_{m-1})_*v & (g_{m})_*v & 0 \\
        1 & \cdots & 1 & 1 & 1 \\
    \end{array}\right].$$
    We row-reduce this matrix as follows.
        \begin{enumerate}
            \item Reduce via elementary row operations such that the top-left $n\times (m-1)$ submatrix $$\left[\begin{array}{ccc} (g_1)_*v & \cdots & (g_{m-1})_*v\\ \end{array}\right]$$ becomes $$\left[\begin{array}{c} I_{(m-1)\times (m-1)} \\ 0_{(n-m+1)\times(m-1)} \\ \end{array}\right]$$ where $I_{(m-1)\times(m-1)}$ is the identity matrix and $0_{(n-m+1)\times(m-1)}$ the zero matrix.
            \item Eliminate each $1$ in the first $m-1$ columns of the bottom row via subtraction. the $(n+1,m)$-entry is now equal to 
            $$1-\alpha\cdot(g_{m})_*v$$ for some vector $\alpha\in\RR^n$ independent of $(g_{m})_*v$ (namely, independent of $g_{m}$), whereas the $(n+1,m+1)$-entry remains $1$.
        \end{enumerate}
    There is a solution provided
    \begin{equation}\labell{e:perp1b}
        1-\alpha\cdot (g_{m})_*v\neq 0.
    \end{equation}

    Assume there is no $g_{m}\in G$ satisfying \cref{e:perp1b}, and hence for all $g\in G$, 
    $$\alpha\cdot g_*v=1.$$
    Averaging, we have
    $$1 = \int_G1\;dg = \int_G \alpha\cdot g_*v\;dg = \alpha\cdot \int_G g_*v\;dg=0,$$
    where the last equality is due to $v\in F^\perp$.  This is a contradiction, and so there exists some $g_{m}\in G$ such that \cref{e:perp1b} is true.  Thus, there is a solution to \cref{e:perp1c}.  Thus, in turn, there is a solution to \cref{e:perp1a}.
\end{proof}

\begin{lemma}\labell{l:perp2}
    Given arrows $f_1,f_2\colon q\to \pi$ in $\Plots(\RR^n/G;[0])$ and $v\in T_0U_q$, $$(f_1)_*v-(f_2)_*v\in\left((T_0\RR^n)^G\right)^\perp.$$
\end{lemma}

\begin{proof}
    Since $q=\pi\circ f_1=\pi\circ f_2$, there is a (not necessarily continuous) function $U_q\to G\colon u\mapsto g_u$ such that $f_2(u)=g_u\cdot f_1(u)$.  Fix $v\in T_0U_q$ and let $\gamma\colon\RR\to U_q$ satisfy $v=\gamma'(0)$.  Consider the curve $(f_1-f_2)\circ\gamma$ in $\RR^n$.  Fixing $t$ and taking the average over $G$:
    \begin{align*}
        \int_G(f_1-f_2)(\gamma(t))\;dg  =&~ \int_G(f_1-g_{\gamma(t)}\cdot f_1)(\gamma(t))\;dg \\
                                        =&~ \int_G f_1(\gamma(t))\;dg - \int_G g_{\gamma(t)}\cdot f_1(\gamma(t))\;dg \\
                                        =&~ 0.
    \end{align*}
    By \cite[Proposition 4.2.1]{DK}, averaging is equal to the orthogonal projection onto the fixed point set $(\RR^n)^G$.  Thus, for any $t\in\RR$, $$(f_1-f_2)(\gamma(t))\in \left((\RR^n)^G\right)^\perp.$$  Differentiating,
    $$(f_1)_*v-(f_2)_*v=\frac{d}{dt}\Big|_{t=0}(f_1-f_2)(\gamma(t))\in \left((T_0\RR^n)^G\right)^\perp.\eqno\qedhere$$
\end{proof}

\begin{corollary}\labell{c:perp2}
    $R_{\{\pi\},[0]}=\left((T_0\RR^n)^G\right)^\perp$.
\end{corollary}

\begin{proof}
    Let $q=\pi$ in \cref{l:perp2}, from which it follows that $R_{\{\pi\},[0]}\subseteq\left((T_0\RR^n)^G\right)^\perp$.  The result now follows from \cref{l:perp1}.
\end{proof}

We now combine the above to prove \cref{p:cinzori}.

\begin{proof}[Proof of \cref{p:cinzori}]
    Set $F:=(T_0\RR^n)^G$. By \cref{l:perp2,l:generator},
    $$T_{[0]}(\RR^n/G)\cong T_{0}\RR^n/R_{\{\pi\},[0]}.$$
    By \cref{c:perp2}, $$T_{0}\RR^n/R_{\{\pi\},[0]}=T_0\RR^n/F^\perp=F.\eqno\qedhere$$
\end{proof}

%% %% %% %%
\subsection{Proper Lie Group Actions}\labell{ss:proper}
%% %% %% %%

We use \cref{p:cinzori} to prove the following theorem, which is the main result of the first author's Master's thesis.

\begin{theorem}[{\cite[Theorem V.6]{cinzori}}]\labell{t:cinzori}
    Given a Lie group $G$ acting properly on a manifold $M$ and $x\in M$, $$T_{[x]}(M/G)\cong\left(T_xM/T_x(G\cdot x)\right)^{G_x}.$$
\end{theorem}

Put differently, the internal tangent space of $[x]\in M/G$ can be identified with the $G_x$-fixed point set of the isotropy action of $G_x$ on a slice through $x$.  Unpacking this sentence, recall that a \textbf{slice through $x$} is a $G_x$-invariant submanifold $S$ of $M$ containing $x$ such that
\begin{enumerate}
    \item $T_xM= T_x(G\cdot x)\oplus T_xS$, and
    \item if $y\in S$ and $g\in G$ such that $g\cdot y\in S$, then $g\in G_x$.
\end{enumerate}

Since $G_x$ fixes $x$, it acts on $T_xM$ linearly (this is called the \textbf{isotropy representation}) and descends to the quotient $T_xM/T_x(G\cdot x)$; we typically identify this quotient with the slice $S$ when convenient, which is allowed by the Slice Theorem below.  Denote by $G\times_{G_x}S$ the quotient by the anti-diagonal action of $G_x$ on $G\times S$:
$$h\cdot(g,y)=(gh^{-1},h\cdot y);$$ denote its elements by $[g,y]$.  There is a residual $G$-action on $G\times_{G_x}S$ given by $$g\cdot[g',y]=[gg',y].$$

\begin{theorem}[Slice Theorem {\cite[Theorems 2.3.3 and 2.4.1]{DK}}]\labell{t:slice}
    Given a Lie group $G$ acting properly on a manifold $M$ and $x\in M$, there is a slice $S$ through $x$, a $G$-invariant open neighborhood $U$ of $x$, and a $G$-equivariant diffeomorphism
    $$F\colon U\to G\times_{G_x} S=G\times_{G_x}\left(T_xM/T_x(G\cdot x)\right)$$
    sending $x$ to $[1_G,0]$.
\end{theorem}

The Slice Theorem induces a local model on the orbit space $M/G$.  To prove this, we first show that equivariant diffeomorphisms descend to quotients.

\begin{lemma}\labell{l:eqvt-descent}
    Given a Lie group $G$ acting on manifolds $M$ and $N$, a $G$-equivariant smooth map $\varphi\colon M\to N$, and quotient maps $\pi_M\colon M\to M/G$ and $\pi_N\colon N\to N/G$, there is a diffeologically smooth $\widecheck{\varphi}\colon M/G\to N/G$ making the following diagram commute:
    $$\xymatrix{
        M \ar[r]^{\varphi} \ar[d]_{\pi_M} & N \ar[d]^{\pi_N} \\
        M/G \ar[r]_{\widecheck{\varphi}} & N/G. \\
    }$$
    Moreover, if $\varphi$ is a diffeological diffeomorphism, then so is $\widecheck{\varphi}$.
\end{lemma}

\begin{proof}
    Define $\widecheck{\varphi}([x]):=[\varphi(x)]$.  Since $\varphi$ is $G$-equivariant, this is well-defined.
    
    Let $p$ be a plot of $M/G$.  Shrinking $U_p$, there is a lift $\widehat{p}$ of $p$ to $M$, and $$\widecheck{\varphi}\circ p=\pi_N\circ\varphi\circ\widehat{p};$$ thus $\widecheck{\varphi}$ is diffeologically smooth, proving the first statement.

    If $\varphi$ is a diffeomorphism, then the same argument yields a diffeologically smooth $\widecheck{\varphi^{-1}}\colon N/G\to M/G,$ which is the inverse of $\widecheck{\varphi}$.
\end{proof}

The following is known (see, for instance, \cite[Lemma 4.1, proof of Lemma 5.9]{KW}), but we include the proof for completeness.

\begin{proposition}[Local model of orbit spaces]\labell{p:local-model}
    In the notation of \cref{t:slice}, there is a diffeological diffeomorphism
    $$\Psi\colon U/G\to V/G_x$$
    sending $[x]$ to $[0]$, where $V:= T_xM/T_x(G\cdot x)$.
\end{proposition}

\begin{proof}
    Denote by $H$ the stabilizer $G_x$.  It follows from \cref{t:slice,l:eqvt-descent} that $F$ descends to a diffeological diffeomorphism $U/G\to (G\times_{H}V)/G$.  It thus suffices to show that there is a diffeological diffeomorphism $j\colon V/H\to (G\times_{H}V)/G$.

    To this end, denote elements of $(G\times_{H}V)/G$ by $\llbracket g,v\rrbracket$, and elements of $V/H$ by $[v]_H$.  Define 
    $$j([v]_H):=\llbracket 1_G,v\rrbracket.$$
    Given $h\in H$,
    $$j([h\cdot v]_H)=\llbracket 1_G,h\cdot v\rrbracket=\llbracket h,v\rrbracket=\llbracket 1_G,v\rrbracket,$$
    and so $j$ is well-defined.  Moreover, by definition, we have the commutative diagram
    $$\xymatrix{
        V \ar[r]^(0.4){i} \ar[d]_{\pi_V} & G\times_H V \ar[d]^{\pi_G} \\
        V/H \ar[r]_(0.35){j} & (G\times_H V)/G \\
    }$$
    where the vertical maps are quotient maps and $i\colon V\to G\times_H V$ is the smooth inclusion
    $$i(v):=[1_G,v];$$
    note that $i=\pi_\Delta\circ\iota_2$ where $\iota_2\colon V\to G\times V$ is the inclusion $v\mapsto (1_G,v)$ and $\pi_\Delta\colon G\times V\to G\times_H V$ is the quotient map by the anti-diagonal action.

    Suppose $j([v_1]_H)=j([v_2]_H)$.  Unraveling definitions, it follows that there are $g\in G$ and $h\in H$ such that $(g,v_1)=(h^{-1},h\cdot v_2)$ in $G\times V$. In particular, $v_1=h\cdot v_2$, and so $[v_1]_H=[v_2]_H$. It follows that $j$ is injective.

    Suppose $p$ is a plot of $(G\times_H V)/G$.  Shrinking $U_p$, there is a lift $\widehat{p}$ of $p$ against $\pi_G$, and a further lift $\widetilde{p}$ against $\pi_\Delta$.  If $\pr_2\colon G\times V\to V$ is the projection map, then $q:=\pi_H\circ\pr_2\circ\widetilde{p}$ is a plot of $V/H$.  We claim that $j\circ q=p$.

    Denote $\widetilde{p}(u)$ by $(g_u,v_u)$.  Then $$j\circ q(u)=\llbracket 1_G,v_u\rrbracket$$ whereas $$p(u)=\pi_G\circ\pi_\Delta\circ\widetilde{p}(u)=\llbracket g_u,v_u\rrbracket=\llbracket 1_G,v_u\rrbracket.$$  Thus $q$ is a lift of $p$ against $j$, and thus $j$ is a subduction.  Since injective subductions are diffeological diffeomorphisms \cite[Article 1.49]{iglesias}, this completes the proof.
\end{proof}

Together with the locality of the internal tangent space, the local model allows us to port the result of \cref{p:cinzori} to orbit spaces by proper Lie group actions.

\begin{proof}[Proof of \cref{t:cinzori}]
    Let $U$ be as in \cref{t:slice}.  By \cref{i:local,i:invt} of \cref{p:intTsp} and \cref{p:local-model}, 
    $$T_{[x]}(M/G)\cong T_{[x]}(U/G)\cong T_{[0]}(V/G_x)$$
    where $V=T_xM/T_x(G\cdot x)$. By \cref{p:cinzori},
    $$T_{[x]}(M/G)\cong (T_0V)^{G_x}.\eqno\qedhere$$
\end{proof}

%%%%%%%%%%%%%%%%%%%%%%%%%%%%%%%%%%%%%%%%%%%%%%%%%%%%%%%%%%%%%%%%%%%%%%%%%%%%%%%
\section{Internal Tangent Bundles and the Orbit-Type Stratification}\labell{s:intTbdles}
%%%%%%%%%%%%%%%%%%%%%%%%%%%%%%%%%%%%%%%%%%%%%%%%%%%%%%%%%%%%%%%%%%%%%%%%%%%%%%%

In this section, we define the internal tangent bundle, the stratified tangent bundle, and prove that there is a bijection between these that commutes with the tangent projections and restricts to a linear isomorphism on each fiber (\cref{p:bijection}).  This will allow us to identify the underlying sets of these two constructions.  

While the smooth structure on the internal tangent bundle is given by a diffeology, that on the stratified tangent bundle is traditionally given by a Sikorski structure (or an equivalent formalization) that is compatible with a stratification.  We use so-called triples to compare these, showing that the two smooth structures are ``compatible'' (\cref{p:tbdle-orbitsp}).  Moreover, one may ask when the diffeology and the Sikorski structure on the tangent bundle induce one another.  We show that this is the case if and only if there are no singular orbit-type strata (\cref{t:reflexive}).  We end the paper with an example that in the case of singular orbit-type strata, the topologies induced by the diffeology and Sikorski structure on the tangent bundle do not have to agree (\cref{x:different top}).

%% %% %%
\subsection{The Internal Tangent Bundle}\labell{ss:intTbdle}
%% %% %%

\begin{definition}[Internal tangent bundle]\labell{d:intTbdle}
    Let $X$ be a diffeological space.
    \begin{enumerate}
        \item Define the \textbf{internal tangent bundle of $X$} to be the set $$TX:=\coprod_{x\in X}T_xX$$ and the \textbf{internal tangent projection} to be the map $\tau_X\colon TX\to X$ sending $v\in T_xX$ to $x$.
    
        \item For each plot $p\in\calD_X$, define $$Tp\colon TU_p\to TX$$ as follows: for $u\in U_p$ and $v\in T_uU_p$, $$Tp(v)=(p\circ\tr_{u})_*((\tr_{-u})_*v),$$ where $\tr_{-u}$ is translation by $-u$ in $\RR^{n}$ with $n=\dim U_p$.  We have the following commutative diagram.
        $$\xymatrix{
            U_p\times\RR^{n} \ar@{}[r]|(.375){\cong} & \coprod_{u\in U_p}T_0(U_p-u)  \ar[d]_{\coprod_u\tr_{u*}}^{\cong} \ar@/^1pc/[drr]^(0.7){\quad\coprod_u(p\circ\tr_u)_*} && \\
             & TU_p \ar@{-->}[rr]_{Tp} \ar[d]_{\tau_p} && TX \ar[d]^{\tau_X} \\
             & U_p \ar[rr]_{p} && X.
        }$$

        \item\labell{i:dvs-diffeol} The diffeology on $TX$ is the finest diffeology such that $Tp$ is diffeologically smooth for each plot $p\in\calD_X$ and  $\tau_X\colon TX\to X$ is a so-called ``diffeological vector pseudo-bundle''.  Explicitly, following \cite[Remark 4.7]{CW}, the plots are generated by parametrizations of the form $$U\mapsto TX\colon u\mapsto\sum_{i=1}^kr_i(u)Tq_i\circ g_i(u)\in T_{p(u)}X$$ in which there exist plots $p$ and $q_i$ of $X$, $i=1,\dots,k$, and each of the maps $r_i\colon U\to\RR$ and $g_i\colon U\to TU_{q_i}$ are smooth such that for each $i$,
        $$\tau_X\circ Tq_i\circ g_i=p.$$
        Here, when $k=0$, we understand that the parametrization factors through the zero section.
        
        \item\labell{i:TF} Let $F\colon X\to Y$ be a diffeologically smooth map.  Define $TF\colon TX\to TY$ to be $$F_*|_x\colon T_xX\to T_{F(x)}Y\colon p_*v\mapsto (F\circ p)_*v$$ for each $x\in X$, as in \cref{d:intTsp}.\qedhere
    \end{enumerate}
\end{definition}

The diffeology defined above is called the ``dvs diffeology'' in \cite[Definition 4.10]{CW}.  It is a modification of what is called ``Hector's diffeology'' \cite{hector,hector--macias-virgos} so that the diffeology possesses desired bundle properties.

\begin{example}[Tangent bundle of a manifold]\labell{x:TM}
    Let $M$ be a smooth manifold. It follows from \cref{x:mfld} that the diffeology on the internal tangent bundle to $M$ is generated by plots of the form $T(\varphi_\alpha^{-1})$ where $\{\varphi_\alpha\}$ is an atlas.  Therefore, the internal tangent bundle is equal to the standard one.
\end{example}

\begin{example}[Proper free actions]\labell{x:M/G-free}
    Let $G\circlearrowright M$ be a proper and free group action.  It follows from the Quotient Manifold Theorem \cite[Theorem 21.10]{lee:smooth} and \cref{x:TM} that $T(M/G)$ is standard.
\end{example}

\begin{example}[Wedge sum of lines]\labell{x:wedge-sum}
    Consider two copies of the real line, $\RR_i$ ($i=1,2$), and let $X:=\RR_1\vee\RR_2$, the quotient diffeological space obtained by identifying the two origins with quotient map $\pi_X\colon\RR_1\amalg\RR_2\to X$.  The internal tangent space at $[0]$ is isomorphic to $\RR^2$ \cite[Example 3.17]{CW}, and for this example we identify these.  Let $q_i\colon\RR\to\RR_i$ be the inclusion map composed with $\pi_X$ for $i=1,2$.  Let $g_i\colon U\to TU_{q_i}$ be the constant maps $u\mapsto\displaystyle\frac{d}{dt}\Big|_0\in T_0U_{q_i}$ and $r_i\colon U\to\RR$ be arbitrary smooth maps.  Then
    \begin{equation}\labell{e:wedge-sum1}
    u\mapsto r_1(u)Tq_1\circ g_1(u)+r_2(u)Tq_2\circ g_2(u)=(r_1(u),r_2(u))\in\RR^2
    \end{equation}
    is a plot of $TX$.  Here, $p$ is the constant map to the class $[0]$ in $X$. Note that the plot \cref{e:wedge-sum1} generally cannot be realized as being induced by a single curve; a sum of curves is required.

    Continuing with this same space, note that any plot $p$ of $X$ that switches from $\pi_X(\RR_1)$ to $\pi_X(\RR_2)$ must pause at $[0]$ for a non-zero amount of time, by definition of the quotient diffeology.  We can construct a plot to $TX$ with this in mind as follows: fix $\eps>0$, let $U$ above be $\RR$, and replace each $g_i$ with 
    \begin{gather*}
        g_1(u)=\begin{cases}
           \displaystyle e^{1/(u+\eps)}\frac{d}{dt}\Big|_{t=-e^{1/(u+\eps)}} & \text{if $u<-\eps$,}\\
            0 & \text{if $u\geq-\eps$;}\\
        \end{cases}\\
        g_2(u)=\begin{cases}
            0 & \text{if $u\leq\eps$,}\\
            \displaystyle e^{-1/(u-\eps)}\frac{d}{dt}\Big|_{t=e^{-1/(u-\eps)}} & \text{if $u>\eps$.}\\
        \end{cases}
    \end{gather*}
    In this case, the plot
    $$u\mapsto r_1(u)Tq_1\circ g_1(u)+r_2(u) Tq_2\circ g_2(u)\in T_{p(u)}X$$ is well-defined with composition with $\tau_X$ equal to
    \begin{align*}
        &\begin{aligned}[b]
        u\mapsto\begin{cases}
        \left[-e^{1/(u+\eps)}\right]\in\pi_X(\RR_1) & \text{if $u<-\eps$,}\\
        [0] & \text{if $u\in[-\eps,\eps]$,}\\
        \left[e^{-1/(u-\eps)}\right]\in\pi_X(\RR_2) & \text{if $u>\eps$.}\\
        \end{cases}
        \end{aligned}\\[-\baselineskip]
        &\qedhere
    \end{align*}
\end{example}

%% %% %%
\subsection{Sikorski Spaces \& the Orbit-Type Stratification}\labell{ss:ots}
%% %% %%

In this section, we prove that there is a canonical bijection between the internal tangent bundle of the orbit space via a proper Lie group action and the stratified tangent bundle that is fiber-wise linear isomorphic (\cref{p:bijection}).  To define the stratified tangent bundle, we first define stratified spaces and their tangent bundles.  Traditionally, a stratified space is defined starting with a topological space and adding conditions.  Instead, we will take the approach of \cite{sniatycki}, starting with Sikorski spaces, a generalization of smooth spaces beyond manifolds using functional structures, and then defining a stratified such space.  This has the benefit of having a smooth structure from the beginning that endows each stratum with its smooth manifold structure.  The stratified tangent bundle then becomes straightforward to define, being automatically equipped with a Sikorski structure.  Many of the following definitions follow \cite{sniatycki,watts:phd}.

\begin{definition}[Sikorski space]\labell{d:sikorski}
    Given a set $X$, a \textbf{Sikorski (differential) structure on $X$} is a family of real-valued functions $\calF_X$ satisfying
    \begin{enumerate}
        \item \textbf{Smooth compatibility:} For any positive integer $k$, any $g\in\CIN(\RR^k)$, and any $f_1,\dots,f_k\in\calF_X$, $$g(f_1,\dots,f_k)\in\calF_X.$$
        \item \textbf{Locality:} If $f\colon X\to\RR$ and for every $x\in X$ there is an open neighborhood $U$ of $x$ (with respect to the initial topology induced by $\calF_X$, the weakest topology for which all elements of $\calF_X$ are continuous) and $f_x\in\calF_X$ satisfying $$f|_U=f_x|_U$$ then $f\in\calF_X$.
    \end{enumerate}
    A set $X$ equipped with a Sikorski structure $\calF_X$ is called a \textbf{Sikorski space}.

    A function $F\colon X\to Y$ between Sikorski spaces is \textbf{Sikorski smooth} if $F^*f\in\calF_X$ for every $f\in\calF_Y$.  If $F$ is injective and $\calF_X=F^*(\calF_Y)$, then $F$ is a \textbf{Sikorski embedding}.  If $F$ is invertible with Sikorski smooth inverse, then $F$ is called a \textbf{Sikorski diffeomorphism}. 

    The collection of all Sikorski spaces with Sikorski smooth maps between them forms a category denoted $\Sik$.
\end{definition}

  This category $\Sik$ is closed under taking subsets, quotients, products, and coproducts \cite{sniatycki}.  We give some constructions and examples below.

\begin{example}[Smooth manifolds]\labell{x:mfld2}
    Let $M$ be a smooth manifold. The \textbf{standard Sikorski structure on $M$} is the collection of all smooth real-valued functions, $\CIN(M)$.  In fact, smooth manifolds form a full subcategory of $\Sik$.
\end{example}

\begin{definition}[Sikorski subspace]\labell{d:sik-subsp}
    Given a Sikorski space $X$ and a subset $Y$, the \textbf{subspace Sikorski structure} on $Y$ is the Sikorski structure $\calF_Y$ defined as follows: $f\colon Y\to\RR$ is in $\calF_Y$ if for every $y\in Y$ there is an open neighborhood $U$ of $y$ in $X$ and $f_y\in\calF_X$ such that $$f|_{U\cap Y}=f_y|_{U\cap Y}.$$  The inclusion of $Y$ into $X$ is a Sikorski embedding with respect to the Sikorski subspace structure.
\end{definition}

\begin{example}[Semi-algebraic variety]\labell{x:semi-alg-var2}
    Let $S\subseteq\RR^n$ be a semi-algebraic variety (see \cref{x:semi-alg-var}). The Sikorski subspace structure $\calF_S$ on $S$ is induced by $\RR^n$.  Moreover, if $S$ is closed in $\RR^n$, then $\calF_S=\CIN(\RR^n)|_S$, the restrictions of smooth functions on $\RR^n$ to $S$.
\end{example}

\begin{definition}[Quotient Sikorski structure]\labell{d:quot-sik}
    Given a Sikorski space $X$ and an equivalence relation $\sim$ on $X$ with quotient map $\pi\colon X\to X/\!\sim$, the \textbf{quotient Sikorski structure} $\calF_\sim$ on $X/\!\sim$ consists of all real-valued functions $f$ such that $\pi^*f\in\calF_X$.
\end{definition}

\begin{example}[Orbit space of a Lie group action]\labell{x:orbit-sp2}
    Let $G\circlearrowright M$ be a Lie group action.  The orbit space $M/G$ comes equipped with the quotient Sikorski structure.
\end{example}

\begin{definition}[Subcartesian space]\labell{d:subcart}
    A Sikorski space $X$ is \textbf{subcartesian} if the initial topology induced by $\calF_X$ is Hausdorff, and for every $x\in X$, there is an open neighborhood $U$ of $x$ that is Sikorski diffeomorphic to a Sikorski subspace of some Euclidean space.  (Some authors also require that the initial topology be second-countable.  The spaces we consider satisfy this condition.)
\end{definition}

\begin{example}[Local semi-algebraic variety]\labell{x:local semi-alg}
    If $X$ is a subcartesian space so that each $x\in X$ is Sikorski diffeomorphic to a semi-algebraic variety, then we call $X$ a \textbf{local semi-algebraic variety}.
\end{example}

\begin{example}[Subspace topology]\labell{x:sub-top}
    Let $X$ be a Sikorski space with Sikorski structure $\calF_X$ and $Y\subseteq X$.  The subspace Sikorski structure $\calF_Y$ induces an initial topology equal to the subspace topology on $Y$ \cite[Proposition 2.1.8]{sniatycki}.
\end{example}

We will apply this language to the setting of an orthogonal representation of a compact Lie group. Fix a compact Lie group $G$ and an orthogonal action of it on $\RR^m$.  Denote by $P(\RR^m)$ the ring of polynomials, and by $P(\RR^m)^G$ the ring of $G$-invariant polynomials.  By Hilbert's Basis Theorem, $P(\RR^m)^G$ is finite-generated as an $\RR$-algebra; that is, there exist $\sigma_1,\dots,\sigma_n\in P(\RR^m)^G$ such that for any $p\in P(\RR^m)^G$, there is a polynomial $q\in P(\RR^n)$ such that $$p=q(\sigma_1,\dots,\sigma_n).$$  Without loss of generality, we may assume the polynomials $\sigma_i$ are homogeneous.  The map $$\sigma=(\sigma_1,\dots,\sigma_n)\colon\RR^m\to\RR^n$$ is called the \textbf{Hilbert map}.  Schwarz extended this result about the Hilbert map from polynomials to smooth functions.

\begin{theorem}[Schwarz' Theorem \cite{schwarz}]\labell{t:schwarz}
    Given an orthogonal action of a compact Lie group $G$ on $\RR^m$ with Hilbert map $\sigma$, $$\sigma^*\CIN(\RR^n) = \CIN(\RR^m)^G$$ where $\CIN(\RR^m)^G$ is the ring of $G$-invariant smooth functions.
\end{theorem}

Schwarz' Theorem can be recast in terms of the orbit space: the Hilbert map separates $G$-orbits, and so descends to an injection $i\colon\RR^m/G\to\RR^n$.  In fact, $i$ is a Sikorski embedding onto a semi-algebraic variety; moreover, this result extends to proper actions on manifolds, yielding orbit spaces that are local semi-algebraic varieties.

\begin{corollary}\labell{c:schwarz}
    Given a proper Lie group action $G\circlearrowright M$, the orbit space $M/G$ equipped with its quotient Sikorski structure is a local semi-algebraic variety; in particular, it is subcartesian.
\end{corollary}

\begin{proof}
    The quotient Sikorski structure on $M/G$ is exactly the ring of diffeologically smooth real-valued functions $M/G\to\RR$ with respect to the quotient diffeological structure.  Thus, the initial topology on $M/G$ induced by the quotient Sikorski structure is contained within the D-topology on $M/G$ induced by the quotient diffeology.

    On the other hand, the quotient topology on $M/G$ is equal to the D-topology (\cref{x:quot-top}).  If $U$ is a D-open set in $M/G$ with $x\in M$ such that $[x]\in U$, then there is a smooth $G$-invariant bump function $b\colon M\to\RR$ with support in the $G$-invariant open set $\pi_M^{-1}(U)$ and equal to $1$ at $x$.  Then $b$ descends to a Sikorski smooth function $\widecheck{b}\colon M/G\to\RR$ with support in $U$ and equal to $1$ at $[x]$.  Therefore, $x$ is an interior point of $U$ with respect to the initial topology.  Since $[x]\in U$ is arbitrary, it follows that $U$ is open in the initial topology.  Therefore, the two topologies are equal.
    
    In particular, we may continue proving the corollary locally, where ``locally'' is unambiguous.  By \cref{p:local-model}, and the fact that $M$ admits $G$-invariant partitions of unity, we may assume that $M=\RR^n$ and $G$ is a compact group acting orthogonally; note that $\Psi$ in this proposition is a Sikorski diffeomorphism automatically since it is a diffeological diffeomorphism.

    The result now followings from \cref{t:schwarz} and the Tarski-Seidenberg Theorem \cite{seidenberg,tarski}, which states that the image of a semi-algebraic set under a polynomial map (such as $\sigma$) is a semi-algebraic set.
\end{proof}

The classical way of equipping a stratified space with a smooth structure uses charts, which are the same as the local diffeomorphisms used in the definition of a subcartesian space.  Some of the terminology in the literature may be different; for example, ``differentiable spaces'' may be used instead of Sikorski structures \cite[Subsection 1.3.4]{pflaum}.  However, these are equivalent to the definition below, which we will employ instead.

\begin{definition}[Stratified subcartesian space]\labell{d:strat-subcart}
    A subcartesian space $X$ is a \textbf{stratified subcartesian space} if it is equipped with a locally finite partition $\calP$, called a \textbf{stratification}, whose elements are locally closed connected submanifolds (with respect to their Sikorski subspace structures), called \textbf{strata}, satisfying the following \textbf{Frontier Condition}:
    for $P_1,P_2\in\calP$ such that $$P_2\cap \overline{P_1}\neq\emptyset,$$ either $P_1=P_2$ or $P_2\subseteq\overline{P_1}\smallsetminus P_1$.
\end{definition}

In general, stratifications can be nasty, and we desire ones that have a well-behaved local structure.  This is typically captured by the quality of being smoothly locally trivial:

\begin{definition}[Smoothly locally trivial stratification]\labell{d:loc-triv}
    A stratified subcartesian space $X$ with stratification $\calP$ is \textbf{smoothly locally trivial} if for every $P\in\calP$ and $x\in P$, 
    \begin{enumerate}
        \item there is an open neighborhood $U$ of $x$ in $P$ such that $\{U\cap Q\mid Q\in\calP\}$ is a stratification of $U$, 
        \item there is a stratified subcartesian space $S$ and $y\in S$ such that $\{y\}$ is a stratum of $S$, and
        \item there is a Sikorski diffeomorphism $F\colon U\to P\times S$ sending strata diffeomorphically onto strata. \qedhere
    \end{enumerate}
\end{definition}

\begin{definition}[Orbit-Type Stratification on $M$]\labell{d:ots1}
    Given a proper Lie group action $G\circlearrowright M$, denote by $\rho_x$ the representation of $G_x$ on $T_xM/T_x(G\cdot x)$ induced by the isotropy representation on $T_xM$.  A point $x\in M$ has \textbf{orbit type} $(H,\rho)$ for some closed subgroup $H\leq G$ and $H$-representation $\rho$ if there is some $g\in G$ such that $G_x=gHg^{-1}$ and there is an isomorphism of representations $\lambda$ satisfying $$\lambda(\rho(h)\cdot v)=\rho_x(ghg^{-1})\cdot\lambda(v).$$
    The \textbf{orbit-type stratification} is given by the (non-empty) strata $$M_{(H,\rho)}:=\{x\in M\mid \text{$x$ has orbit type $(H,\rho)$}\}.\eqno\qedhere$$
\end{definition}

These orbit types are equal to the ``local'' orbit/action types of \cite{DK}.  The orbit-type stratification on $M$ turns it into a stratified subcartesian space; see \cite[Theorem 4.3.7]{pflaum}, \cite[Theorem 2.7.4]{DK}, or \cite[\S3.5]{wall}.  Moreover, this stratification descends to one on the orbit space:

\begin{definition}[Orbit-type stratification on $M/G$]\labell{d:ots2}
    Given a proper Lie group action $G\circlearrowright M$, the \textbf{orbit-type stratification on $M/G$} is given by the strata
    $$(M/G)_{(H,\rho)}:= M_{(H,\rho)}/G.\eqno\qedhere$$
\end{definition}

The orbit-type stratification of $M/G$ turns it into a smoothly locally trivial stratified subcartesian space \cite[Theorem 4.3.5, Proposition 4.3.7]{sniatycki}; see also \cite[Corollary 4.3.11, Theorem 4.4.6]{pflaum} and \cite[\S2.7]{DK}.  

\begin{theorem}[$M/G$ is a stratified subcartesian space]\labell{t:ots-strat}
    Given a proper Lie group action $G\circlearrowright M$, the orbit-type stratification on $M/G$ makes it into a stratified subcartesian space.  Moreover, the stratification is smoothly locally trivial.
\end{theorem}

The connection between slices and the orbit-type strata is through the fixed-point sets of the slices.

\begin{proposition}\labell{p:local-model-strat}
    Given a proper Lie group action $G\circlearrowright M$ and $x\in M$, let $P$ be the orbit-type stratum of $M/G$ containing $[x]$.  There is a $G$-equivariant open neighborhood $U$ of $x$ and a diffeomorphism $\psi\colon P\cap U/G\to V^{G_x}$ where $V:=T_xM/T_x(G\cdot x)$.
\end{proposition}

\begin{proof}
    This is the combination of \cref{p:local-model} with the standard method of constructing the orbit-type strata on $M/G$ via slices \cite[\S2.7]{DK}; namely, $F$ in \cref{t:slice} restricts to a diffeomorphism $$U\cap M_{(G_x,\rho_x)}\to G\times_{G_x}V^{G_x}.$$ This descends to a diffeomorphism whose composition with $j^{-1}$ from the proof of \cref{p:local-model} yields $\psi$ as required.
\end{proof}

We now wish to define the stratified tangent bundle to the orbit space of a proper Lie group action.  This requires some further language from the theory of subcartesian spaces.

\begin{definition}[Zariski tangent bundle]\labell{d:zariskiTbdle}
    Given a subcartesian space $X$ and a point $x\in X$, the \textbf{Zariski tangent space of $X$ at $x$} is the set of all derivations $v\colon\calF_X\to\RR$; that is, $v$ is $\RR$-linear and satisfies Leibniz' Rule: $$v(fg)=f(x)v(g)+g(x)v(f);$$
    denote this by $T^Z_xX$.

    The \textbf{Zariski tangent bundle} is the disjoint union $$T^ZX:=\coprod_{x\in X}T^Z_xX$$ equipped with a Sikorski structure generated by the tangent projection $$\tau^Z_X\colon T^ZX\to X\colon T^Z_xX\ni v\mapsto x$$ and the differentials $$df(v):=v(f)$$ for all $f\in\calF_X$.  That is, $g\colon T^ZX\to\RR$ is Sikorski smooth if locally, $g$ takes the form $$\widetilde{g}\circ(h\circ\tau^Z_X,df_1,\dots,df_k)$$ for $h,f_i\in\calF_X$, $k$ finite, and $\widetilde{g}\in\CIN(\RR^{k+1})$.  
\end{definition}

\begin{definition}[Stratified tangent bundle]\labell{d:stratTbdle}
    Given a stratified subcartesian space $X$ with stratification $\calP$, the \textbf{stratified tangent bundle} $T^\str X$ is the Sikorski subspace 
    $$T^\str X:=\coprod_{P\in\calP}TP\subseteq T^ZX.\eqno\qedhere$$
\end{definition}

This is equivalent to the definition in \cite{pflaum}.  We are now ready for the main result of this subsection.

\begin{proposition}\labell{p:bijection}
    Given a proper Lie group action $G\circlearrowright M$, there is a bijection between $T(M/G)$ and $T^\str(M/G)$ that respects the tangent projection maps and is fiber-wise linearly isomorphic.  Moreover, for any orbit-type stratum $S$ of $M$, the inclusion $T(S/G)$ into $T(M/G)$ is an induction.
\end{proposition}

\begin{proof}
    The first statement is immediate from \cref{t:cinzori}.  Fix an orbit-type stratum $S$ of $M$.  Then $S$ is $G$-invariant, $S/G$ is a manifold (being an orbit-type stratum of $M/G$), and $T(S/G)\subseteq T(M/G)$.  Given a plot $\sum_i r_i(Tq_i\circ g_i)$ of $T(M/G)$ with image in $T(S/G)$, using the same notation as in \cref{d:intTbdle}, each $q_i$ lifts to a plot $\widehat{q_i}$ of $M$ with image in $S$, after shrinking each $U_{q_i}$.  Since $S$ is an embedded submanifold of $M$, its inclusion is an induction, and $\sum_ir_i(T\widehat{q_i}\circ g_i)$ is a plot of $TS$.  It follows that $\sum_ir_i(Tq_i\circ g_i)$ is a plot of $T(S/G)$.
\end{proof}

%% %% %%
\subsection{Compatible Triples}\labell{ss:comp-triples}
%% %% %%

\cref{p:bijection} can be made stronger, but we need to compare the diffeology on $T(M/G)$ and the Sikorski structure on $T^\str(M/G)$.  To do this, we use the language of triples and the functors $\Pi$ and $\Phi$ discussed in \cite[Introduction, \S2.3]{watts:phd} and utilized/studied in \cite{BKW,virgin,KW:convex}.  Specifically for proofs of the following, see \cite[\S2.3]{watts:phd} or \cite[\S2]{BKW}.  In light of \cref{p:bijection}, \emph{we will henceforth identify the underlying sets of $T(M/G)$ and $T^\str(M/G)$.}

\begin{definition}[The functors $\Pi$ and $\Phi$]\labell{d:piphi}
    Define the functor $\mathbf{\Pi}\colon\Sik\to\Diffeol$ on objects as follows: Given a Sikorski space $X$, $\mathbf{\Pi}(X)$ is the diffeological space $X$ with diffeology $\Pi\calF_X$ defined to be all parametrizations $p$ of $X$ for which $f\circ p\in\CIN(U_p)$ for all $f\in\calF_X$.  Given a Sikorski smooth map $F\colon X\to Y$, this is automatically diffeologically smooth as a map $\mathbf{\Pi}(X)\to\mathbf{\Pi}(Y)$, and so $\mathbf{\Pi}$ fixes maps.

    Define the functor $\mathbf{\Phi}\colon\Diffeol\to\Sik$ on objects as follows: given a diffeological space $X$, $\mathbf{\Phi}(X)$ is the Sikorski space $X$ with Sikorski structure $\Phi\calD_X$ defined to be all real-valued functions $f$ for which $f\circ p\in\CIN(U_p)$ for all $p\in\calD_X$.  Given a diffeologically smooth map $F\colon X\to Y$, this is automatically Sikorski smooth as a map $\mathbf{\Phi}(X)\to\mathbf{\Phi}(Y)$, and so $\mathbf{\Phi}$ fixes maps.   

    Given a Sikorski space $X$, the Sikorski structure is \textbf{reflexive} if $$\Phi\Pi\calF_X=\calF_X.$$
    
    Given a diffeological space $X$, the diffeology is \textbf{reflexive} if $$\Pi\Phi\calD_X=\calD_X.\eqno\qedhere$$
\end{definition}

\begin{proposition}[Reflexive Stability]\labell{p:stability}
    For any Sikorski space $X$, the diffeology $\Pi\calF_X$ is reflexive.  For any diffeological space $X$, the Sikorski structure $\Phi\calD_X$ is reflexive.
\end{proposition}

\begin{remark}\labell{r:stability}
The full subcategory of $\Sik$ of reflexive Sikorski spaces and the full subcategory of $\Diffeol$ of reflexive diffeological spaces are isomorphic categories \cites{watts:phd,BKW}.  
\end{remark}

As suggested by the above definitions, it makes sense to equip a set with both a diffeology and a Sikorski structure.

\begin{definition}[Compatible and reflexive triples]\labell{d:triples}
    Given a set $X$ equipped with a diffeology $\calD_X$ and a Sikorski structure $\calF_X$, the triple $(\calD_X,X,\calF_X)$ is called a \textbf{compatible triple} if $f\circ p\in\CIN(U_p)$ for all $p\in\calD_X$ and $f\in\calF_X$.  If additionally $\calD_X=\Pi\calF_X$ and $\calF_X=\Phi\calD_X$, then we say that the triple is \textbf{reflexive}. 
\end{definition}

We can rephrase Schwarz' Theorem above using this language.

\begin{corollary}[Corollary of Schwarz' Theorem]\labell{c:schwarz2}
    Given a proper Lie group action $G\circlearrowright M$, the following is a compatible triple $$(\calD_{M/G},M/G,\calF_{M/G})$$ in which $\calF_{M/G}=\Phi\calD_{M/G}$ is subcartesian.
\end{corollary}

We now explore the triple $$(\calD_{T(M/G)},T(M/G),\calF_{T(M/G)}),$$ where $\calD_{T(M/G)}$ is the diffeology on the internal tangent bundle defined in \cref{d:intTbdle}, and $\calF_{T(M/G)}$ is the Sikorski structure on $T(M/G)=T^\str(M/G)$ defined in \cref{d:stratTbdle}.  Our goal now is to strengthen \cref{p:bijection}, and show that this triple is compatible.  To do this, we need to compare internal tangent vectors in the diffeological sense with the derivations of the Zariski tangent space in the Sikorski sense.

\begin{proposition}\labell{p:derivation}
    Given a diffeological space $X$, the internal tangent vectors are derivations $\Phi\calD_X\to\RR$, and the evaluation $$\langle \cdot,\cdot\rangle\colon TX\times\Phi\calD_X\to\RR$$ is smooth.
\end{proposition}

\begin{remark}\labell{r:derivation}
    A similar result appears in \cite[Remark 3.21]{CW}, where they show that any internal tangent vector can be treated as a derivation on $\Phi\calD_X$.  In fact, if $X$ equipped with the Sikorski structure $\Phi\calD_X$ is subcartesian, then the Zariski tangent bundle $T^ZX$ is exactly the so-called external tangent bundle of \cite{CW}.  Thus, it follows from Schwarz' Theorem that the external tangent bundle of $M/G$ is exactly the Zariski tangent bundle with respect to the subcartesian structure.
\end{remark}

\begin{proof}[Proof of \cref{p:derivation}]
    Fix $x\in X$, a pointed plot $p\in\Plots(X;x)$, and $v\in T_0U_p$. For $f\in\Phi\calD_X$ define
    $$\langle Tp(v),f\rangle:= d(f\circ p)|_0(v)=\frac{d}{dt}\Big|_0 f\circ p(tv),$$
    where we identify $T_0U_p$ with $\RR^{\dim U_p}$.  This is $\RR$-linear in $f$ and satisfies Leibniz' Rule for products of functions in $\Phi\calD_X$, and hence forms a derivation of $\Phi\calD_X$ at $x$.
    
    Suppose $g\colon p\to p'$ is an arrow in $\Plots(X;x)$ and set $v'=g_*v$. 
    \begin{align*}
        \langle Tp(v),f\rangle =&~ \frac{d}{dt}\Big|_0 (f\circ p)(tv) \\
            =&~ \frac{d}{dt}\Big|_0 (f\circ p'\circ g)(tv) \\
            =&~ d(f\circ p')|_0(g_*v)\\
            =&~ d(f\circ p')|_0(v') \\
            =&~ \langle Tp'(v'),f \rangle.
    \end{align*}

    Extending the definition of $\langle \cdot,\cdot\rangle$ linearly over elements of $TX$, it follows that we have a well-defined map $\langle\cdot,\cdot\rangle\colon TX\times\Phi\calD_X\to\RR$.

    To check that it is smooth, consider the plot
    $$U\to TX\times \Phi\calD_X\colon u\mapsto \left(\sum_{i=1}^k r_i(u) Tq_i\circ g_i(u),s(u)\right),$$
    where we use the same notation as in \cref{i:dvs-diffeol} of \cref{d:intTbdle}, and $s$ is a plot in the functional diffeology of $\Phi\calD_X$ (\cref{d:functional-diffeol}).  Set $u'_i:=\tau_{q_i}\circ g_i(u)$ for $u\in U$, where $\tau_{q_i}\colon TU_{q_i}\to U_{q_i}$ is the tangent projection.  Composing with $\langle\cdot,\cdot\rangle$: 
    \begin{align*}
        &   ~\left\langle \sum_{i=1}^k r_i(u) Tq_i\circ g_i(u),s(u)\right\rangle \\
        =&  ~\sum_{i=1}^kr_i(u)\left\langle Tq_i\circ g_i(u),s(u)\right\rangle\\
        =&  ~\sum_{i=1}^kr_i(u)\left\langle(q_i\circ\tr_{u'_i})_*(\tr_{-u'_i})_*(g_i(u)),s(u)\right\rangle\\ 
        =&  ~\sum_{i=1}^kr_i(u)\frac{\del}{\del t}\Big|_{t=0}s(u)\circ(q_i\circ\tr_{u'_i})(t(\tr_{-u'_i})_*(g_i(u)))\\
        =&  ~\sum_{i=1}^kr_i(u)\frac{\del}{\del t}\Big|_{t=0} s^\sharp(u,q_i\circ\tr_{u'_i}(t(\tr_{-u'_i})_*(g_i(u))))
    \end{align*}
    where we again identify the tangent space of Euclidean space at $0$ with Euclidean space itself.  The last expression is smooth in $u$, completing the proof.
\end{proof}

We are now ready to prove:

\begin{proposition}\labell{p:tbdle-orbitsp}
    Given a proper Lie group action $G\circlearrowright M$, $$(\calD_{T(M/G)},T(M/G),\calF_{T(M/G)})$$ is a compatible triple.
\end{proposition}

\begin{proof}
    Using the same notation as in \cref{i:dvs-diffeol} of \cref{d:intTbdle}, let  
    $$u\mapsto \sum_{i=1}^kr_i(u)Tq_i\circ g_i(u)\in T_{p(u)}(M/G)$$ be a plot of $T(M/G)$.  Following \cref{d:zariskiTbdle}, the composition
    $$f\circ \tau_{M/G}\circ \left(\sum_{i=1}^k r_i\cdot(Tq_i\circ g_i)\right)=f\circ p$$ is smooth since $\calF_{M/G}=\Phi\calD_{M/G}$ by \cref{c:schwarz2}.

    The composition
    $$df\circ\left(\sum_{i=1}^k r_i\cdot(Tq_i\circ g_i)\right)=\sum_{i=1}^k r_i\cdot\langle Tq_i\circ g_i,f\rangle$$ is smooth by \cref{p:derivation}.

    By the definitions of $\calD_{T(M/G)}$ and $\calF_{T(M/G)}$, the result follows.
\end{proof}

We require the following technical lemma for the proof of the main result of this section, below.

\begin{lemma}\labell{l:reflexive}
    Given a compact Lie group $G$ acting orthogonally on $\RR^m$, we can choose the Hilbert map $$\sigma=(\sigma_1,\dots,\sigma_n)$$ such that $$\sigma_1(x)=|x|^2$$ for all $x\in\RR^m$
\end{lemma}

\begin{proof}
    The function $$f\colon\RR^m\to\RR\colon x\mapsto|x|^2$$ is a $G$-invariant polynomial since the action is orthogonal.  Suppose $\sigma_1,\dots\sigma_n$ is a generating set of the $\RR$-algebra $P(\RR^m)^G$.  There is a polynomial $q\colon\RR^n\to\RR$ such that $$f=q(\sigma_1,\dots,\sigma_n).$$ Since each $\sigma_i$ is homogeneous, $q$ only depends on $\sigma_i$s that are linear or quadratic.  For $k\leq n$, let $\sigma_1,\dots,\sigma_k$ be all linear generating invariant polynomials; without loss of generality assume these are linearly independent. If $k<n$, after changing coordinates, the representation decomposes 
    $$\RR^m\cong\RR^k\oplus\RR^{m-k},$$ where $G$ acts trivially on the factor $\RR^k$ and $\sigma_{k+1},\dots,\sigma_n$ can be chosen to be independent of the coordinates of this factor. The problem now reduces to the orthogonal representation of $G$ on $\RR^{m-k}$.  Therefore, without loss of generality, suppose $k=0$.

    If $f=\sigma_i$ for some $i$, then we are done.  Otherwise, $f$ is a linear combination of quadratic $\sigma_i$; say,
    $$f=\sum_{i=1}^\ell a_i\sigma_i$$
    for $a_i\in\RR$.  In this case, we can swap $\sigma_1$ for $f$, and $\{f,\sigma_2,\dots,\sigma_n\}$ is a generating set for $P(\RR^m)^G$.
\end{proof}

\begin{theorem}[Reflexivity of $T(M/G)$]\labell{t:reflexive}
    Given a connected manifold $M$ and a proper Lie group action $G\circlearrowright M$,
        \begin{equation}\labell{e:reflexive1}
            \calF_{T(M/G)}\subseteq\Phi\calD_{T(M/G)}
        \end{equation}
    with equality if and only if there is exactly one orbit type.  Consequently, the triple 
            \begin{equation}\labell{e:reflexive2}
                (\calD_{T(M/G)},T(M/G),\calF_{T(M/G)})
            \end{equation}
            is reflexive if and only if there is exactly one orbit type.
\end{theorem}

\begin{proof}
    The containment in \cref{e:reflexive1} follows from \cref{p:tbdle-orbitsp}.

    If there is only one orbit type, then $M/G$ is a connected manifold, and hence a single stratum in the orbit-type stratification of $M/G$.  Thus, the internal tangent bundle and the stratified tangent bundle coincide with the standard tangent bundle of the manifold $M/G$, which itself is manifold.  Thus, we have equality in \cref{e:reflexive1}, and the triple \cref{e:reflexive2} is reflexive.

    To prove the converse, we will suppose that $M/G$ has two distinct orbit-type strata $S_1$ and $S_2$ such that $S_2\subset\overline{S_1}$.  We will construct a diffeologically smooth function with respect to $\calD_{T(M/G)}$ that is not in $\calF_{T(M/G)}$.  Since $\calF_{M/G}$ contains smooth bump functions and the initial topology it induces equals the D-topology induced by $\calD_{M/G}$, we only need to work locally and can assume that $M=\RR^m$ with $G$ compact and acting orthogonally (\cref{p:local-model}).  Since the orbit-type stratification on $\RR^m/G$ is smoothly locally trivial (\cref{t:ots-strat}), the proof follows from the case in which $S_2$ is a point.

    Thus, suppose $S_2$ is a point, which we can choose to be $[0]$ for $0\in\RR^m$ by choosing our local model appropriately.  By \cref{l:reflexive}, we can choose the Hilbert map $\sigma=(\sigma_1,\dots,\sigma_n)\colon\RR^m\to\RR^N$ such that $\sigma_1(z)=|z|^2$ and each $\sigma_i$ is a homogeneous invariant polynomial of degree at least $2$. We now adapt the function constructed in \cite[Proposition 3.1]{KW:convex} to the current setting, keeping much of the same notation.  For each $m\in\NN\smallsetminus\{0\}$, define $\varphi_m\colon\RR\to\RR$ to be smooth on $(0,\infty)$, supported on $(0,2)$, and equal to $y^{m+1/2}$ if $y\in(0,1)$.  Then $\varphi_m$ is $C^m$ everywhere with bounded derivatives of order up to or equal to $m$, but each derivative of order greater than $m$ is unbounded on any punctured neighborhood of $0$.

    Let $b\colon\RR\to\RR$ be smooth, vanishing on $(\infty,-1]\cup[1,\infty)$, equal to $-1$ at $0$, strictly decreasing on $[-1,0]$ and strictly increasing on $[0,1]$.  Define for each $m\in\NN\smallsetminus\{0\}$
    $$h_m(x,y):=x-\frac{1}{m}b\left(my\right).$$
    Each $h_m$ is smooth with bounded derivatives of all positive orders, and the open sets $$U_m:=\{(x,y)\mid h_m(x,y)>0\}$$ satisfy $U_{i}\supset U_{i+1}$ for all $i\in\NN\smallsetminus\{0\}$ with
    $$\bigcap U_i = \big((0,\infty)\times\RR\big)\cup\{(0,0)\}=:X.$$

    Let $c_m$ be a bound on the absolute value of all partial derivatives of $\varphi_m\circ h_m$ of positive order less than $m+1$.  For each $k\in\NN\smallsetminus\{0\}$,
    $$p_{k}:=\sum_{m=k+1}^\infty \frac{1}{c_m 2^m}\varphi_m\circ h_m$$ converges for all $(x,y)\in\RR^2$ with $C^{k+1}$ limit, which is smooth when $x>0$. On the other hand,
    $$q_{k}:=\sum_{m=1}^k\frac{1}{c_m 2^m}\varphi_m\circ h_m$$ is a $C^{k+1}$ function on $U_k$. Moreover, $f=(p_k+q_k)|_X$.  Thus, $f$ is smooth on $X^\circ$, the interior of $X$, and it and all partial derivatives extend continuously to all of $X$.  By a theorem of Kriegl \cite[Theorem 1.5]{kriegl}\footnote[1]{In Kriegl's paper, given a convex subset $X\subseteq\RR^n$, a function $f\colon X\to\RR$ is ``smooth'' if for every smooth curve $c\colon\RR\to\RR^n$ with image in $X$, the composition $f\circ c$ is smooth in the usual sense.}, for any smooth curve $c\colon\RR\to\RR^2$ with image in $X$, the composition $f\circ c$ is smooth.  Let $p$ be a plot of $X$ in the subset diffeology induced by $\RR^2$.  By Boman's Theorem \cite{boman}, $f\circ p$ is smooth.  Since $p$ is arbitrary, $f$ is diffeologically smooth with respect to the subset diffeology on $X$.

    Let $P=(x_1,dx_1)\colon T\RR^N=\RR^{2N}\to\RR^2.$  We claim $f\circ P|_{T(\RR^m/G)}$ does not extend to a smooth function on any open neighborhood of $0\in \RR^{2N}$.  Assume otherwise: let $V$ be an open neighborhood of $0\in\RR^{2N}$ such that $f\circ P|_{T(\RR^m/G)\cap V}$ extends to a smooth function on $V$. Fix $k\in\NN\smallsetminus\{0\}$ such that $(0,1/k)\in P(V)$, and let $z\in T_{[0]}(\RR^m/G)=\RR^N$ such that $P(0,z)=(0,1/k)$.  Consider the curve $\gamma\colon\RR\to\RR^{2N}=\RR^N\times\RR^N$ given by $$\gamma\colon t\mapsto \left(t,\,\underbrace{0,\dots,0}_{n-1},\,\frac{1}{k},\,\underbrace{0,\dots,0}_{n-1}\right).$$
    Since $h_m(P(0,z))>0$ for each $m$ from $1$ to $k-1$, $$\varphi_m\circ h_m\circ P$$ is smooth on some open neighborhood $W\subseteq V$ of $(0,z)$ for all of these $m$.  Since $p_k$ is $C^{k+1}$ on $\RR^2$, we have 
    $$p_k+\sum_{m=1}^{k-1}\frac{1}{c_m 2^m}\varphi_m\circ h_m$$ equal to a $C^{k+1}$ function on $P(W)$.  Subtracting this function from $f$ yields $\varphi_k\circ h_k|_X$ (ignoring the constant $\frac{1}{c_k2^k}$), which must extend to a $C^{k+1}$ function on $P(W)$.  In particular, $\varphi_k\circ h_k$ has bounded $k+1$st derivatives on $X^\circ\cap P(W)$.  Pre-composing with $P\circ\gamma$ and restricting to $\gamma^{-1}(W)$, $$\varphi_k\circ h_k\circ P\circ\gamma$$ also has bounded $k+1$st derivatives on $\gamma^{-1}(W)$.

    However, for $t\in\gamma^{-1}(W)$, 
    $$\varphi_k\circ h_k\circ P\circ\gamma(t)=\varphi_k\circ h_k\left(t,\frac{1}{k}\right)=\varphi_k(t).$$  But $\varphi_k$ does not have bounded $k+1$st derivatives on any punctured neighborhood of $0$, a contradiction.

    By \cref{p:tbdle-orbitsp}, $\calD_{T(M/G)}$ is contained in $\Pi\calF_{T(M/G)}$; this latter diffeology is exactly the subset diffeology of $T(M/G)$ as a subset of $\RR^{2N}$ by \cite[Proposition 3.2]{BKW}.  Therefore $f$ is in $\Phi\calD_{T(M/G)}$, but not in $\calF_{T(M/G)}$.  We conclude that given the existence of the two distinct strata $S_1$ and $S_2$, the triple \cref{e:reflexive2} is not reflexive.
\end{proof}

We end this paper with a few words on topology.  In general, the D-topology of $T(M/G)$ is not equal to the initial topology induced by $\calF_{T(M/G)}$.  While it follows from the definition of a compatible triple and  \cref{p:tbdle-orbitsp} that the initial topology is contained in the D-topology, this can be a strict containment.  Of course, in the case of a connected manifold $M$ and one orbit-type stratum, the topologies are indeed equal, as both tangent bundles are isomorphic to the standard one.

\begin{figure}
    \includegraphics[align=c,width=150px]{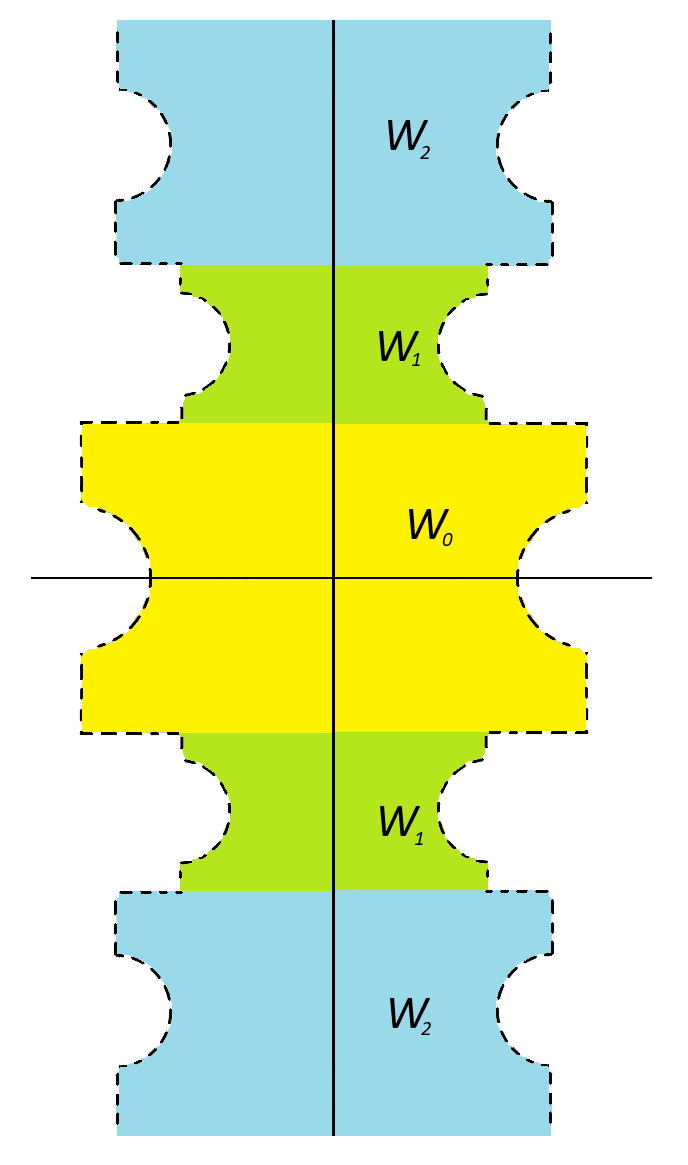}
    \hspace{0.25in}
    \includegraphics[align=c,width=120px]{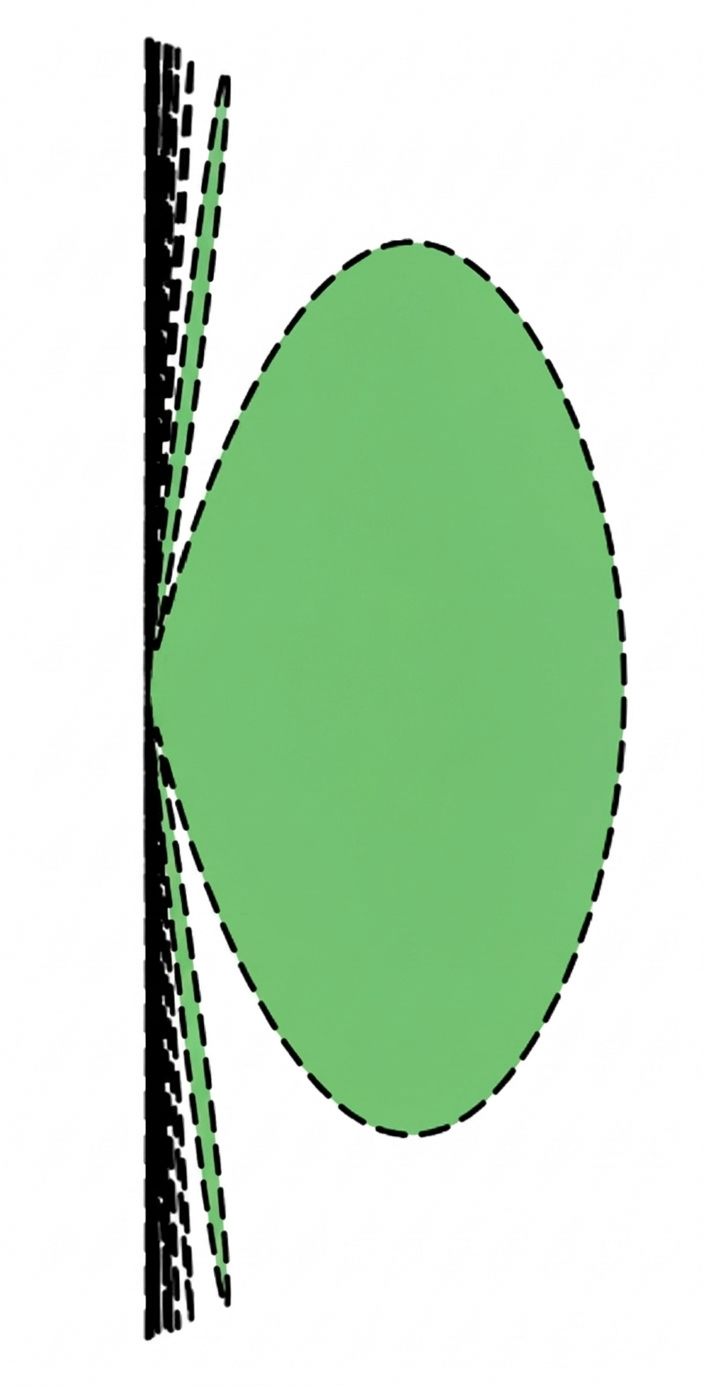}
    \hspace{0.25in}
    \includegraphics[align=c,width=80px]{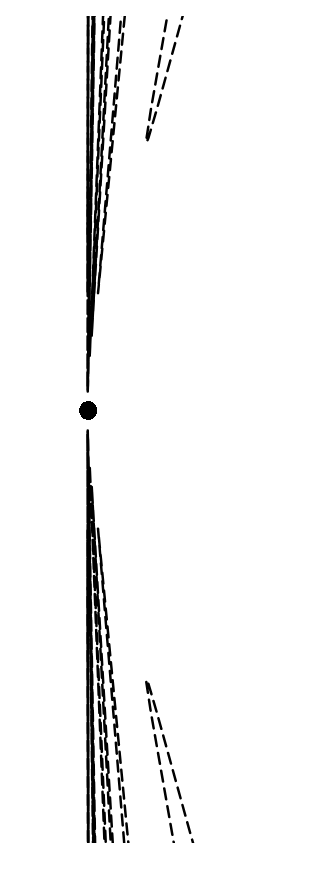}
    \caption{Left: Part of the open set $W$, showing the union of $W_0$, $W_1$, and $W_2$.\\ Center: An open neighborhood of the singularity of $T(\RR/\ZZ_2)$ in the quotient topology that is not in the (Euclidean) subspace topology.  The boundary of this set in polar coordinates is given by the function
    $$r(\theta) = \frac{1}{2}-\left(\frac{1}{4}+\frac{\theta^2}{\pi^2}\right)\sin\!\left(\frac{3}{\theta^2-\pi^2/4}\right)$$ for $\theta\in(-\pi/2,\pi/2)$.  (The local minima of the oscillations form a sequence that converges in the Euclidean topology to the origin as $\theta$ increases to $\pi/2$.)\\ Right: Zoomed in image of the boundary of the open set about the origin.}
    \labell{f:W}
\end{figure}

\begin{example}[$\ZZ_2\circlearrowright\RR$]\labell{x:different top}
    Consider the action of $\ZZ_2$ on $\RR$ by reflection across $0$ with quotient map $\pi$.  The topology induced by the Sikorski structure $\calF_{T(\RR/\ZZ_2)}$ is equal to the subspace topology induced by $\RR^2$ (\cref{x:sub-top}).  In particular, it is first-countable.  We claim that the D-topology induced by $\calD_{T(\RR/\ZZ_2)}$ is not first-countable.

    Assume otherwise: Let $\{U_i\}_{i\in\NN},$ where we include $0$ in $\NN$, be a countable neighborhood basis about the $0$-vector at $[0]\in\RR/\ZZ_2$.  For each $i$, let $V_i=(T\pi)^{-1}(U_i)$, which is an open $\ZZ_2$-invariant neighborhood of the axis $\{0\}\times\RR \subset T\RR=\RR^2$.  Without loss of generality, for each $i$ assume there exists $r_i>0$ such that $V_i$ is contained in $(-r_i,r_i)\times\RR$.  Let $b_i$ be a boundary point of $V_i$ contained in $[0,\infty)\times\{i\}$, set $\eps_i=\min\{\pr_1(b_i)/2,1/4\}$, and define the $\ZZ_2$-invariant open set 
    $$B_i:=\bigcup_{e_1,e_2\in\{\pm1\}}e_1 B_{\eps_i}(e_2b_i)$$
    where $B_\eps(x)$ is the ball of radius $\eps$ centered at $x\in\RR^2$.
    For each $i$, let $$W_i:=(V_i\smallsetminus\overline{B_i})\cap\left(\RR\times\left(\left(i-\frac{2}{3},i+\frac{2}{3}\right)\cup\left(-i-\frac{2}{3},-i+\frac{2}{3}\right)\right)\right).$$
    
    Finally, let $W=\bigcup_{i\in\NN}W_i$, which is an open $\ZZ_2$-invariant neighborhood of $\{0\}\times\RR$ satisfying $(T\pi)^{-1}(T\pi(W))=W$ (see the left side of \cref{f:W}).  Since $T\pi$ generates the diffeology on $T(\RR/\ZZ_2)$, if follows from the definition of D-topology (\cref{d:dtop}) that $T\pi(W)$ is an open neighborhood of $0\in T_{[0]}\RR/\ZZ_2$.  If $T(\RR/\ZZ_2)$ were first countable at $0\in T_{[0]}(\RR/\ZZ_2)$, then for some $i$, $U_i\subseteq T\pi(W).$  But then $V_i\subseteq W$.  However, by construction, this cannot be the case: we removed the non-empty set $V_i\cap\overline{B_i}$ from $V_i$ in the definition of $W_i$. This is a contradiction, and the D-topology on $T(\RR/\ZZ_2)$ is not first countable, hence not equal to the initial topology induced by $\calF_{T(\RR/\ZZ_2)}$.  (An example of what $T\pi(W)$ might look like is illustrated in \cref{f:W} in the center.)
\end{example}

%%%%%%%%%%%%%%%%%%%%%%

\printbibliography

\end{document}